\documentclass[11pt,a4paper]{article}
\usepackage[margin=2.35cm]{geometry}
\usepackage[T1]{fontenc}
\usepackage[utf8]{inputenc}
\usepackage{lmodern}
\usepackage{amsmath,amssymb,amsfonts,amsthm,mathtools}
\usepackage{bm}
\usepackage{enumitem}
\usepackage{needspace}
\usepackage{hyperref}
\usepackage{float}   
\usepackage{tikz}  
\hypersetup{
  pdftitle={Radial reparameterization with prescribed\\integrability on finite joins},
  pdfauthor={Tiren Huang, Yaokai Bian},
  pdfkeywords={ radial reparameterization; finite join;
growth energy; tail integrability; Sobolev parametrization; Edwards sphere.},
  hidelinks
}

\theoremstyle{plain}
\newtheorem{theorem}{Theorem}[section]
\newtheorem{lemma}[theorem]{Lemma}
\newtheorem{proposition}[theorem]{Proposition}
\newtheorem{corollary}[theorem]{Corollary}
\theoremstyle{definition}

\newtheorem{example}[theorem]{Example}
\theoremstyle{remark}

\newcommand{\R}{\mathbb{R}}
\newcommand{\Haus}{\mathcal{H}}
\newcommand{\Ts}{\mathcal{T}}
\newcommand{\id}{\operatorname{id}}
\DeclareMathOperator{\Lk}{Lk}
\DeclareMathOperator{\dist}{dist}

\title{\Large\textbf{Radial reparameterization on finite joins and near-critical Sobolev parametrizations of the Edwards sphere}}
\author{\normalsize Ti Ren Huang$^{1,*}$, Bian  Yao Kai $^{2}$\\
\scriptsize School of Science, Zhejiang Sci-Tech University, Hangzhou 310018, China$^{1}$\\
\scriptsize School of Mathematical Sciences, East China Normal University, Shanghai 200241, China$^{2}$\\
\scriptsize E-mail: htiren@zstu.edu.cn;  5127550009@stu.ecnu.edu.cn.}

\begin{document}

\date{}
\maketitle

\begingroup
\renewcommand{\thefootnote}{\fnsymbol{footnote}}
\footnotetext[1]{Corresponding author: Ti Ren Huang.}
\endgroup

\begin{abstract}
We construct homeomorphisms from the polyhedral Edwards sphere $X$
onto $S^5$ with finite logarithmically weakened fourth-power derivative
energy, including the iterated-logarithmic scale
$t^4/\{\log(e+t)[\log\log(e^e+t)]^{1+\varepsilon}\}$ for every
$\varepsilon>0$. The same map belongs to $W^{1,p}(X)$ for every
$1\le p<4$ in the simplexwise Sobolev sense. Given any initial
homeomorphism, the construction preserves its values on the suspension
circle and approximates both the map and its inverse uniformly.
For a suitable initial homeomorphism, the resulting map also preserves
Hausdorff $5$-measure zero sets in both directions, giving affirmative
answers to Questions~13 and~14 of Heinonen and Semmes.
The construction is based on a radial reparameterization theorem for finite pure
joins $Z=K*J$, where $\dim K=q-1$, $\dim J=d$, and $q\ge2$.
For a continuous map that is locally Lipschitz off $J$, any prescribed
finite, nonnegative, nondecreasing growth function $\Psi$ with
$\int_1^\infty\Psi(t)t^{-q-1}\,dt<\infty$ can be made integrable
in the derivative by a radial change supported near $J$.
Finally, for every integer $q\ge2$, a fixed twisting homeomorphism
remains outside $W^{1,q}$ under every admissible scalar radial
reparameterization.
\end{abstract}

\noindent\textbf{Keywords:} radial reparameterization; finite join;
growth energy; tail integrability; Sobolev parametrization; Edwards sphere.

\smallskip
\noindent\textbf{MSC (2020):} 46E35; 30L10; 57Q15.

\section{Introduction}\label{sec:introduction}
Let $H^3$ be the Poincar\'e homology $3$-sphere with a finite
piecewise linear manifold triangulation, and set
\[
 X=\Sigma^2H^3=H^3*J,\qquad J=S^0*S^0,\qquad \Gamma=J\subset X.
\]
We equip a fixed linear realization of $X$ with its induced
Euclidean metric; $S^5\subset\R^6$ carries its usual induced
metric. The Edwards--Cannon theorem gives a homeomorphism
from $X$ onto $S^5$~\cite{Cannon,Edwards}, whereas the
polyhedral metric precludes a Lipschitz homeomorphism onto
the standard sphere~\cite{SS}.

This obstruction led Heinonen and Semmes~\cite[Questions 13--14]{HS}
to ask about weaker forms of regularity. Question~14 asks for a
homeomorphism in $W^{1,p}(X)$ for some $p\ge1$, in the simplexwise
Sobolev sense; Question~13 asks about preservation of Hausdorff
$5$-measure zero sets. In their discussion of these problems,
David, Pankka, and Tyson~\cite{DPT}
place the Sobolev condition on the maximal five-dimensional
simplices. This is the convention adopted here.

We seek a single parametrization with both this Sobolev regularity
and preservation of null sets in both directions. The analytic issue
is that local bi-Lipschitz regularization off the suspension circle
does not control the total derivative energy near that circle.
We address this issue by a radial change of coordinates, formulated
first for general finite joins.

Let $Z=K*J$ be a finite pure join, with $\dim K=q-1$ and
$\dim J=d$. A continuous map $g:Z\to\R^N$ may be locally Lipschitz away from $J$
even though its local Lipschitz bounds grow arbitrarily fast near $J$.
We ask whether a change of coordinates in the domain can make the
derivative of the composition integrable.

In the present setting, the change of coordinates is chosen as part
of the construction. In join coordinates, a point is written as
$[y,z,r]$, with $y\in K$, $z\in J$, and $0\le r\le1$, where
$r=0$ corresponds to $J$. We use radial reparameterizations
\[
 \Phi([y,z,r])=[y,z,\varphi(r)],
 \qquad
 u=g\circ\Phi,
\]
where $\varphi:[0,1]\to[0,1]$ is an increasing homeomorphism
adapted to the annular Lipschitz bounds of $g$. Near $J$, the
radial factor in the volume element is comparable to
$r^{q-1}\,dr$. This accounts for the transverse dimension $q$,
rather than the total dimension $q+d$, in the tail-integrability
condition.
To state the main result, let $K$ and $J$ be nonempty finite
pure simplicial complexes with disjoint vertex sets, and equip
$Z=K*J$ with the induced Euclidean metric of a fixed linear
realization.  We write $\Ts_{q+d}(Z)$ for the set of maximal
simplices of $Z$ and $D_\Delta u$ for the weak derivative
of $u$ on $\Delta^\circ$; $|D_\Delta u|$ denotes its operator
norm. The space $W^{1,p}(Z,\R^N)$ is understood simplexwise:
a map $u$ belongs to this space if it is continuous on $Z$
and its restriction to each maximal simplex interior belongs
to $W^{1,p}(\Delta^\circ,\R^N)$. Further conventions are
given in Section~\ref{sec:preliminaries}.

\begin{theorem}\label{thm:radial}
Let $Z=K*J$, where $\dim K=q-1$, $\dim J=d$, $q\ge2$, and $d\ge0$.
Suppose $g:Z\to\R^N$ is continuous and locally Lipschitz on $Z\setminus J$.
Let $\Psi:[0,\infty)\to[0,\infty)$ be finite and nondecreasing, with
\begin{equation}\label{eq:growth-tail-condition}
 \int_1^\infty\frac{\Psi(t)}{t^{q+1}}\,dt<\infty.
\end{equation}
For every neighborhood $U$ of $J$ in $Z$, there is an increasing
homeomorphism $\varphi:[0,1]\to[0,1]$ whose radial map
$
 \Phi([y,z,r])=[y,z,\varphi(r)]
$
is a self-homeomorphism of $Z$, fixes $J$, equals the identity on
$Z\setminus U$, and is locally bi-Lipschitz on $Z\setminus J$.
The composition $u=g\circ\Phi$ belongs to $W^{1,p}(Z,\R^N)$ for
every $1\le p<q$ and satisfies
\[
 \sum_{\Delta\in\Ts_{q+d}(Z)}\int_{\Delta^\circ}
 \Psi(|D_\Delta u|)\,d\Haus_Z^{q+d}<\infty.
\]
\end{theorem}

The radial map preserves each simplex, so $u|_J=g|_J$ and $u(Z)=g(Z)$.
It also preserves injectivity and local bi-Lipschitz regularity off $J$
whenever $g$ has these properties. We prescribe the growth function first
and then choose $\Phi$; a common majorant yields the countable-family
version. Taking $U$ sufficiently small
gives uniform approximation of the original map and, when $g$ is a
homeomorphism, of its inverse as well.

For the Edwards sphere, the transverse dimension is $q=4$.
Combining relative regularization off $\Gamma$ with the logarithmic
consequence of the general theorem yields the following result.

For homeomorphisms $f,h:X\to S^5$, write
\[
 d_{\mathrm{hom}}(f,h)=\sup_{x\in X}d_{S^5}(f(x),h(x))
 +\sup_{y\in S^5}d_X(f^{-1}(y),h^{-1}(y)).
\]
This distance controls the uniform error of both the maps and their
inverses.

\begin{theorem}\label{thm:edwards}
For every homeomorphism $h_0:X\to S^5$ and every $\eta>0$, there is a homeomorphism
$f:X\to S^5$ agreeing with $h_0$ on $\Gamma$, locally bi-Lipschitz
on $X\setminus\Gamma$, and satisfying
\begin{equation}\label{eq:main-iterated-energy}
 \sum_{\Delta\in\Ts_5(X)}\int_{\Delta^\circ}
 \frac{|D_\Delta f|^4}
 {\log(e+|D_\Delta f|)
 [\log\log(e^e+|D_\Delta f|)]^{1+\varepsilon}}
 \,d\Haus_X^5<\infty
 \qquad(\varepsilon>0).
\end{equation}
In particular, the same map satisfies
\[
 \sum_{\Delta\in\Ts_5(X)}\int_{\Delta^\circ}
 \frac{|D_\Delta f|^4}
 {[\log(e+|D_\Delta f|)]^{1+\varepsilon}}
 \,d\Haus_X^5<\infty
 \qquad(\varepsilon>0),
\]
and belongs to $W^{1,p}(X)$ for every $1\le p<4$.
Moreover, $d_{\mathrm{hom}}(f,h_0)<\eta$.
\end{theorem}
For a suitable choice of the initial homeomorphism, we also
obtain a homeomorphism $f:X\to S^5$ satisfying the same energy
estimates and
\[
 \Haus_X^5(E)=0
 \quad\Longleftrightarrow\quad
 \Haus_{S^5}^5(f(E))=0
 \qquad(E\subset X),
\]
where Hausdorff measures are understood as outer measures.
Thus a single homeomorphism has both simplexwise Sobolev
regularity for every $1\le p<4$ and preservation of Hausdorff
$5$-measure zero sets in both directions. This gives affirmative
answers to Questions~13 and~14 of Heinonen and Semmes.
The construction combines Lipschitz regularization off the
suspension circle with radial reparameterization, preserving
the prescribed values on the circle throughout.
For the null-set conclusion, the initial homeomorphism is
chosen using the classical Oxtoby--Ulam theorem. The construction
then makes this null-set property compatible with the stated energy
estimates and local bi-Lipschitz regularity off $\Gamma$.

Related regularity results address different constraints.
Gehring's higher-integrability theorem uses quasiconformal distortion
control~\cite[Theorem~1]{GehringIntegrability}; Bonk and
Kleiner~\cite[Theorem~1.1]{BonkKleiner} and Semmes~\cite{Semmes}
study existence and obstructions for quasisymmetric parametrizations.
Oliva and Prats~\cite[Section~2.2]{OlivaPrats} obtain Sobolev
estimates for composition with a fixed quasiconformal mapping.
Here the coordinate change is chosen from the annular Lipschitz
data of the given map. The direct tools for the Edwards application
are Lipschitz approximation off the circle~\cite{TV} and classical
measure transport~\cite{OU,Fathi}.

The proof first fixes the image annuli, and hence their local
Lipschitz bounds. For every admissible sequence of source radii,
the interpolation gives a derivative bound of the form
$|D_\Delta(g\circ\Phi)|\le\Lambda_k/r$ on the $k$th source annulus.
Shrinking its outer radius then moves the energy estimate into an
arbitrarily small tail of the prescribed growth function.
The transverse volume density $r^{q-1}$ is what produces the
exponent $q$, while no growth rate is assumed for the annular data.

Section~\ref{sec:preliminaries} develops the join geometry and radial
estimates. Section~\ref{sec:radial} proves the general theorem, its
simultaneous and relative forms, and the logarithmic energy estimates.
Section~\ref{sec:application} derives the Edwards-sphere application
and its null-set consequence. Section~\ref{sec:growth} distinguishes
growth conditions and establishes the critical radial obstruction.

\section{Finite joins and radial maps}\label{sec:preliminaries}
\subsection{Join coordinates and simplexwise Sobolev spaces}

We write $A\lesssim B$ if $A\le cB$, and $A\asymp B$ if
both inequalities hold. Unless stated otherwise, constants
depend only on the fixed finite realization and the dimensions;
dependence on the initial map is recorded through its annular
Lipschitz constants. Hausdorff measures use a common
normalization, and integration on affine simplices uses
orthonormal Euclidean coordinates.

Let $K$ and $J$ be nonempty finite pure simplicial complexes on disjoint
vertex sets, with
\[
 \dim K=q-1,\qquad \dim J=d,\qquad q\ge2,\quad d\ge0.
\]
A complex is pure if every simplex is contained in a simplex of maximal
dimension. The join $Z=K*J$ is pure of dimension $q+d$, with maximal
simplices $\Delta=\tau^{q-1}*\eta^d$.
Fix a finite linear realization of $Z$ and use its induced Euclidean
metric. We identify each complex with its geometric realization.

In join notation, a point is represented by $[y,z,r]$, where
$y\in K$, $z\in J$, and $0\le r\le1$. At $r=0$, the $y$-coordinate is irrelevant; at $r=1$, the $z$-coordinate is irrelevant. If $\lambda_v$
are the global barycentric coordinate functions, then
\begin{equation*}
 r(x)=\sum_{v\in V(K)}\lambda_v(x),
 \qquad r^{-1}(0)=J,\qquad r^{-1}(1)=K.
\end{equation*}
This defines a continuous piecewise affine function whose restrictions agree on common faces. When $0<r<1$, the normalized barycentric coordinates determine
$y$ and $z$ uniquely and give $x=ry+(1-r)z$. More explicitly, the two factor coordinates have barycentric
coefficients $\lambda_v(x)/r(x)$, for $v\in V(K)$, and
$\lambda_w(x)/(1-r(x))$, for $w\in V(J)$. Each family sums
to one, and its support determines the corresponding factor
simplex. This expression respects common faces. At the endpoints we use
the join identifications.

A continuous piecewise affine map $a:P\to\R^N$ on a finite
linear complex is Lipschitz for the induced Euclidean metric.
Indeed, take a common finite triangulation of a convex cube $Q$
containing $P$, compatible with $P$ and the affine pieces of $a$.
Extend $a$ by assigning values to the remaining vertices and
interpolating affinely. The extension $\widetilde a$ agrees on
common faces and has a finite maximum $L$ of its simplexwise
Lipschitz constants. Subdividing any segment $[x,y]\subset Q$
at the simplex boundaries gives
\[
\begin{aligned}
|a(x)-a(y)|
&=|\widetilde a(x)-\widetilde a(y)|\le \sum_{i=1}^{\ell}
   |\widetilde a(x_i)-\widetilde a(x_{i-1})|\le L\sum_{i=1}^{\ell}|x_i-x_{i-1}|
 = L|x-y|.
\end{aligned}
\]
In particular, all global barycentric functions are Lipschitz,
including across common faces.

A continuous map
$u:Z\to\R^N$ belongs to $W^{1,p}(Z,\R^N)$ if its restriction to
each maximal simplex interior belongs to $W^{1,p}$. Since the complex
is finite, this is equivalent to
\[
 \sum_{\Delta\in\Ts_{q+d}(Z)}
 \int_{\Delta^\circ}\bigl(|u|^p+|D_\Delta u|^p\bigr)
 \,d\Haus_Z^{q+d}<\infty,
\]
where $\Ts_{q+d}(Z)$ is the set of maximal simplices and
$|D_\Delta u|$ is the operator norm of the weak derivative.
The lower-dimensional skeleton has zero $(q+d)$-dimensional measure.
Throughout the paper, $W^{1,p}(Z)$ denotes this simplexwise space.

Since $Z$ is compact and has finite $\mathcal H_Z^{q+d}$-measure,
every continuous map $u:Z\to\R^N$ belongs to $L^p(Z,\R^N)$
for $1\le p<\infty$. Thus, to establish simplexwise Sobolev
regularity, it remains to control the weak derivatives.
Every maximal simplex $\Delta$ meets $J$ in a proper face,
so $\Delta^\circ\subset Z\setminus J$. If $u$ is locally
Lipschitz on $Z\setminus J$, then
$
u|_{\Delta^\circ}\in
W^{1,\infty}_{\mathrm{loc}}(\Delta^\circ,\R^N),
$
and its weak derivative $D_\Delta u$ agrees almost everywhere
with the classical derivative computed in orthonormal coordinates
on $\operatorname{aff}\Delta$.  By a growth function we mean a finite, nonnegative, nondecreasing
function $\Psi$ on $[0,\infty)$. Its simplexwise energy is
\[
 E_\Psi(u;Z)=\sum_{\Delta\in\Ts_{q+d}(Z)}
 \int_{\Delta^\circ}\Psi(|D_\Delta u|)\,d\Haus_Z^{q+d}.
\]
No continuity, convexity, or doubling hypothesis is imposed on $\Psi$.
A change of variables converts the energy near $J$ into the tail
integral in~\eqref{eq:growth-tail-condition}. We retain multiplicative
constants in the argument of $\Psi$ until making this substitution.

\subsection{Metric and volume estimates}

On a maximal simplex $\Delta=\tau^{q-1}*\eta^d$, choose barycentric
coordinates on the two factors. In the standard model these are
\[
 y=(y_0,\ldots,y_{q-1}),\quad z=(z_0,\ldots,z_d),
 \qquad \sum_i y_i=\sum_j z_j=1,
\]
with nonnegative entries. The parametrization is
$P_\Delta(y,z,r)=[y,z,r]$.

The join coordinates scale tangential displacements along $K$ by $r$
and those along $J$ by $1-r$. The following estimate describes how
these tangential components combine with the radial component in
the induced metric, and gives the corresponding volume element.

\begin{lemma}\label{lem:join-estimates}
There is a constant $C\ge1$, uniform over all maximal simplices, such
that for $0<r<1$ and tangent vectors satisfying
$\sum_i\xi_i=\sum_j\zeta_j=0$,
\begin{align*}
 C^{-1}\bigl(\rho^2+r^2|\xi|^2+(1-r)^2|\zeta|^2\bigr)
 &\le |DP_\Delta[\xi,\zeta,\rho]|^2 \le C\bigl(\rho^2+r^2|\xi|^2+(1-r)^2|\zeta|^2\bigr).
\end{align*}
Moreover,
\begin{equation}\label{eq:join-volume}
 d\Haus_Z^{q+d}
 =c_\Delta r^{q-1}(1-r)^d\,dy\,dz\,dr,
 \qquad c_\Delta>0.
\end{equation}
The $z$-integration is omitted when $d=0$. The constants $c_\Delta$
have uniform positive lower and finite upper bounds.
\end{lemma}

\begin{proof}
In  the standard realization,  we have 
\[
 P(y,z,r)=(ry,(1-r)z),\qquad
 V:=DP[\xi,\zeta,\rho]
   =(r\xi+\rho y,(1-r)\zeta-\rho z).
\]
Since 
$|y|,|z|\le1$, the upper estimate follows from
\[
\begin{aligned}
 |V|^2
 &\le 2r^2|\xi|^2+2(1-r)^2|\zeta|^2
      +2\rho^2\bigl(|y|^2+|z|^2\bigr)\le 4\bigl(\rho^2+r^2|\xi|^2+(1-r)^2|\zeta|^2\bigr).
\end{aligned}
\]

For the reverse estimate, we first recover the radial component
from the first $q$ coordinates of $V$. The identities
$\sum_i\xi_i=0$ and $\sum_i y_i=1$ give
$
 \sum_{i=0}^{q-1}(r\xi_i+\rho y_i)=\rho.
$
By the Cauchy--Schwarz inequality,
\[
 |\rho|
 \le \sqrt q\,|r\xi+\rho y|
 \le \sqrt q\,|V|.
\]
The two tangential components consequently satisfy
\[
\begin{aligned}
 r|\xi|
 &\le |r\xi+\rho y|+|\rho|\,|y|
 \le (1+\sqrt q)|V|,\\
 (1-r)|\zeta|
 &\le |(1-r)\zeta-\rho z|+|\rho|\,|z|
 \le (1+\sqrt q)|V|.
\end{aligned}
\]
Thus 
\[
 \rho^2+r^2|\xi|^2+(1-r)^2|\zeta|^2
 \le \bigl(q+2(1+\sqrt q)^2\bigr)|V|^2.
\]

To pass to the given realization of $\Delta$, let $A_\Delta$
be the linear part of the vertex-preserving affine isomorphism
from the standard simplex onto $\Delta$, restricted to their
tangent spaces. This restriction is a linear isomorphism, and
\[
 DP_\Delta[\xi,\zeta,\rho]=A_\Delta V.
\]
Consequently,
\[
 \|A_\Delta^{-1}\|^{-2}|V|^2
 \le |DP_\Delta[\xi,\zeta,\rho]|^2
 \le \|A_\Delta\|^2|V|^2.
\]
Combining this with the standard-model estimates gives the
asserted inequalities on $\Delta$, with a constant independent
of $y,z,r$. Since there are only finitely many maximal simplices,
one constant $C$ works for all of them.

For the volume formula, write
\[
 \tau=[v_0,\ldots,v_{q-1}],
 \qquad
 \eta=[w_0,\ldots,w_d].
\]
Eliminating $y_0$ and $z_0$ using the barycentric constraints,
we obtain
\[
\begin{aligned}
 P_\Delta(y,z,r)
 &=w_0+r(v_0-w_0)
   +\sum_{i=1}^{q-1}ry_i(v_i-v_0)+\sum_{j=1}^{d}(1-r)z_j(w_j-w_0).
\end{aligned}
\]
The vectors
\[
 v_1-v_0,\ldots,v_{q-1}-v_0,\quad
 w_1-w_0,\ldots,w_d-w_0,\quad v_0-w_0
\]
are linearly independent, by the affine independence of the
vertices of $\Delta$. Thus
\[
 ry_1,\ldots,ry_{q-1},\quad
 (1-r)z_1,\ldots,(1-r)z_d,\quad r
\]
form affine coordinates on $\operatorname{aff}\Delta$.
Their coordinate vectors are fixed, so conversion to Euclidean
volume contributes a constant positive factor. Denote this
factor by $c_\Delta$; under the usual normalization of Hausdorff
measure, it is the square root of the determinant of the Gram
matrix of the displayed vectors. The Jacobian matrix of these affine coordinates with respect
to $(y_1,\ldots,y_{q-1},z_1,\ldots,z_d,r)$ is
\[
 \begin{pmatrix}
 rI_{q-1}&0&(y_1,\ldots,y_{q-1})^{\mathsf T}\\
 0&(1-r)I_d&-(z_1,\ldots,z_d)^{\mathsf T}\\
 0&0&1
 \end{pmatrix}.
\]
Its determinant is $r^{q-1}(1-r)^d$, and the change-of-variables
formula therefore gives \eqref{eq:join-volume}, with any fixed
Hausdorff normalization factor absorbed into $c_\Delta$.
The uniform bounds on $c_\Delta$ follow from positivity and
the finiteness of the complex. When $d=0$, $\eta$ is a single
vertex, so there are no independent $z$-coordinates and the
second block is omitted.
\end{proof}

Fix $0<r_0<1/2$. In the region $0<r<r_0$, the lemma gives the uniform
comparisons
\begin{equation*}
 |DP_\Delta[\xi,\zeta,\rho]|^2
 \asymp \rho^2+r^2|\xi|^2+|\zeta|^2,
 \qquad
 d\Haus_Z^{q+d}\asymp r^{q-1}\,dy\,dz\,dr.
\end{equation*}
The comparison constants depend only on the fixed complex and $r_0$.

Integrating over the fixed factor simplices and summing gives, for
$0<s\le r_0$,
\[
 \Haus_Z^{q+d}(\{r<s\})\asymp\int_0^s r^{q-1}\,dr
 \asymp s^q.
\]
Thus the volume scales with exponent $q$, even though the join has
dimension $q+d$. This is because the $d$ directions tangent to $J$
do not collapse as $r\downarrow0$.

The radial parameter is comparable to the distance to $J$.
Since $r$ is globally Lipschitz and vanishes on $J$, while
$x=r(x)y+(1-r(x))z$ with $z\in J$, we have
\[
 r(x)\le\operatorname{Lip}(r)\dist(x,J),\qquad
 \dist(x,J)\le |x-z|\le Dr(x),
 \quad D=\max_{y\in K,\ z\in J}|y-z|.
\]
Thus $r(x)\asymp\dist(x,J)$ for $r(x)<1$, with both sides
zero on $J$. We use $r$ because it is affine on each simplex
and is exactly the coordinate changed by $\varphi$.

\subsection{Radial self-homeomorphisms}

\begin{lemma}\label{lem:radial-map}
Suppose $\varphi:[0,1]\to[0,1]$ is an increasing homeomorphism,
equal to the identity on $[r_0,1]$ for some $0<r_0<1$,
and piecewise affine with finitely many positive-slope pieces on
each compact subinterval of $(0,1]$.
Then $\Phi([y,z,r])=[y,z,\varphi(r)]$ is a self-homeomorphism of $Z$
preserving every simplex and fixing $J$. It equals the identity
on $\{r\ge r_0\}$ and is locally bi-Lipschitz on $Z\setminus J$.
At almost every point of each maximal simplex interior,
\[
 |D_\Delta\Phi|\le C\max\left\{
 |\varphi'(r)|,\frac{\varphi(r)}r,
 \frac{1-\varphi(r)}{1-r}\right\},
\]
where $C$ depends only on the fixed join.
\end{lemma}

\begin{proof}
Since $\varphi(0)=0$ and $\varphi(1)=1$, the map
$(y,z,r)\mapsto[y,z,\varphi(r)]$ respects the join identifications:
at $r=0$ its value is independent of $y$, and at $r=1$ its value
is independent of $z$. It therefore induces a continuous map
$\Phi:Z\to Z$. The same construction with $\varphi^{-1}$ gives
the continuous inverse
\[
 \Phi^{-1}([y,z,r])=[y,z,\varphi^{-1}(r)],
\]
so $\Phi$ is a self-homeomorphism of $Z$.
For $x\in Z$ with $0<r=r(x)<1$,  it can also be written
\[
 \Phi(x)=
 \sum_{v\in V(K)}\frac{\varphi(r)}r\lambda_v(x)v
 +\sum_{w\in V(J)}
   \frac{1-\varphi(r)}{1-r}\lambda_w(x)w.
\]
The two groups of coefficients have sums $\varphi(r)$ and
$1-\varphi(r)$, respectively. Both rescaling factors are positive,
so the new coefficients have the same support as the original
ones. Thus $\Phi$ preserves the smallest face containing $x$,
and the formula agrees on common faces. Applying the same
observation to $\Phi^{-1}$ shows that
$\Phi(\Delta)=\Delta$ for every simplex $\Delta$.
The endpoint identities give $\Phi|_J=\mathrm{id}$, while
$\varphi(r)=r$ on $[r_0,1]$ gives
$\Phi=\mathrm{id}$ on $\{r\ge r_0\}$.

We next verify local bi-Lipschitz regularity for the induced
Euclidean metric. On any compact interval
$[a,b]\subset(0,1)$, the finitely many affine pieces of $\varphi$
have slopes bounded above and bounded away from zero.
Hence $\varphi|_{[a,b]}$ and its inverse are Lipschitz.
Since the denominators are bounded away from zero, the functions
\[
 r\longmapsto\frac{\varphi(r)}r,
 \qquad
 r\longmapsto\frac{1-\varphi(r)}{1-r}
\]
are bounded and Lipschitz on $[a,b]$. The global Lipschitz
properties of $r$ and the barycentric functions $\lambda_v$
therefore make the preceding finite sum Lipschitz on
$\{a\le r\le b\}$. This argument compares points directly in
the ambient Euclidean metric and does not require them to
lie in the same simplex or the same affine piece of $\varphi$.
Repeating it with $\varphi^{-1}$ on
$[\varphi(a),\varphi(b)]$ gives a Lipschitz bound for
$\Phi^{-1}$ on the image of this set. Thus both maps are
locally Lipschitz on $\{0<r<1\}$, including across interpolation
levels and common faces. Near $K$, both maps are the identity.
It follows that $\Phi$ is locally bi-Lipschitz on $Z\setminus J$.

For the derivative estimate, fix a maximal simplex $\Delta$
and a point $x=P_\Delta(y,z,r)\in\Delta^\circ$ at which
$\varphi$ is differentiable at $r$. Every nonzero tangent vector
at $x$ can be written as
\[
 v=DP_\Delta(y,z,r)[\xi,\zeta,\rho],
 \qquad \sum_i\xi_i=\sum_j\zeta_j=0.
\]
Differentiating
$\Phi\circ P_\Delta(y,z,r)=P_\Delta(y,z,\varphi(r))$ gives
\[
 D_\Delta\Phi(x)v
 =
 DP_\Delta(y,z,\varphi(r))
 [\xi,\zeta,\varphi'(r)\rho].
\]
Applying Lemma~\ref{lem:join-estimates} at the source and image
points, respectively, yields
\[
\begin{aligned}
 \frac{|D_\Delta\Phi(x)v|^2}{|v|^2}
 &\le C^2
 \frac{
 |\varphi'(r)|^2\rho^2+
 \varphi(r)^2|\xi|^2+
 (1-\varphi(r))^2|\zeta|^2
 }{
 \rho^2+r^2|\xi|^2+(1-r)^2|\zeta|^2
 }\\
 &\le C^2\max\left\{
 |\varphi'(r)|^2,\,
 \frac{\varphi(r)^2}{r^2},\,
 \frac{(1-\varphi(r))^2}{(1-r)^2}
 \right\}.
\end{aligned}
\]
Taking  the supremum over all nonzero tangent
vectors gives
\[
 |D_\Delta\Phi(x)|
 \le C\max\left\{
 |\varphi'(r)|,\frac{\varphi(r)}r,
 \frac{1-\varphi(r)}{1-r}
 \right\},
\]
where $C$ depends only on the fixed join. The possible
nondifferentiability radii of $\varphi$ form a countable set.
Since $r$ is nonconstant and affine on each maximal simplex,
the corresponding level sets have zero $(q+d)$-dimensional
measure. Hence the estimate holds almost everywhere on
$\Delta^\circ$.
\end{proof}

\section{Radial reparameterization with prescribed integrability}\label{sec:radial}
The next lemma turns convergence of a tail integral into a summable
sequence of annular energy bounds. The annular coefficients are fixed
first; the source radii are then chosen successively.
\subsection{Selection of source radii}

\begin{lemma}\label{lem:tail-selection}
Let $q>0$, $C_0>0$, and $a>0$. Suppose $\Psi$ is finite,
nonnegative, and nondecreasing on $[0,\infty)$, with
$
 \int_1^\infty{\Psi(t)}/{t^{q+1}}\,dt<\infty.
$
For every prescribed sequence $(\Lambda_k)_{k\ge0}$ of positive
numbers, there are radii $s_0=a$ and
$0<s_k\le\min\{s_{k-1}/2,\Lambda_k\}$, $k\ge1$, such that
\begin{equation}\label{eq:joint-radii}
 C_0\Lambda_k^q\int_{\Lambda_k/s_k}^{\infty}
 \frac{\Psi(t)}{t^{q+1}}\,dt\le2^{-k}\qquad(k\ge1).
\end{equation}
For these radii,
\[
 \sum_{k=0}^\infty\int_{s_{k+1}}^{s_k}
 \Psi(\Lambda_k/r)r^{q-1}\,dr<\infty.
\]
\end{lemma}

\begin{proof}
Set $s_0=a$ and choose the remaining radii recursively.
For each fixed $k\ge1$, the tail-integrability assumption gives
\[
 \lim_{s\downarrow0}
 C_0\Lambda_k^q
 \int_{\Lambda_k/s}^{\infty}
 \frac{\Psi(t)}{t^{q+1}}\,dt=0,
\]
since $\Lambda_k>0$ is fixed and $\Lambda_k/s\to\infty$.
Thus, once $s_{k-1}>0$ has been chosen, we may choose $s_k$
sufficiently small so that \eqref{eq:joint-radii} holds and
$
 0<s_k\le\min\{s_{k-1}/2,\Lambda_k\}.
$
The second bound ensures $\Lambda_k/s_k\ge1$, so the tail
integral lies in the region covered by the hypothesis.
The halving condition also gives
$0<s_k\le2^{-k}a$, and hence $s_k\to0$.

For $k\ge1$, nonnegativity of $\Psi$ allows us to enlarge the
radial interval to $(0,s_k)$. With the substitution
$t=\Lambda_k/r$, for which
$r^{q-1}\,dr=-\Lambda_k^q t^{-q-1}\,dt$, we obtain
\[
\begin{aligned}
 C_0\int_{s_{k+1}}^{s_k}
 \Psi(\Lambda_k/r)r^{q-1}\,dr
 &\le C_0\int_0^{s_k}
 \Psi(\Lambda_k/r)r^{q-1}\,dr=C_0\Lambda_k^q
 \int_{\Lambda_k/s_k}^{\infty}
 \frac{\Psi(t)}{t^{q+1}}\,dt\le2^{-k}.
\end{aligned}
\]
The upper bound depends on $s_k$ and the already fixed
$\Lambda_k$, but not on $s_{k+1}$. Thus any subsequent choice
of $s_{k+1}$ satisfying the radius constraints preserves this
estimate. Summing over $k\ge1$ yields
\[
 \sum_{k=1}^{\infty}
 \int_{s_{k+1}}^{s_k}\Psi(\Lambda_k/r)r^{q-1}\,dr
 \le \frac1{C_0}\sum_{k=1}^{\infty}2^{-k}<\infty.
\]

It remains to treat $k=0$, for which no smallness condition
was imposed because $s_0=a$ is prescribed. Since
$r\ge s_1>0$ on $[s_1,s_0]$, monotonicity and finiteness of
$\Psi$ give
\[
 \int_{s_1}^{s_0}\Psi(\Lambda_0/r)r^{q-1}\,dr
 \le
 \Psi(\Lambda_0/s_1)\frac{s_0^q-s_1^q}{q}
 <\infty.
\]
Adding this term to the preceding convergent series proves
the assertion.
\end{proof}

\subsection{Proof of the general reparameterization theorem}

\begin{proof}[Proof of Theorem~\ref{thm:radial}]
Choose $0<r_0<1/2$ so that $\{r<r_0\}\subset U$.
Such a choice is possible because $Z$ is compact,
$r$ is continuous, and $r^{-1}(0)=J$.
We will construct a radial map equal to the identity on
$\{r\ge r_0\}$.

To obtain all subcritical Sobolev estimates in the same
construction, put
\[
 H(t)=\frac{t^q}{[\log(e+t)]^2},
 \qquad
 \widehat\Psi(t)=\Psi(t)+H(t).
\]
The function $H$ is nondecreasing, since $q\ge2$ and
\[
 \frac{tH'(t)}{H(t)}
 =q-\frac{2t}{(e+t)\log(e+t)}>0
 \qquad(t>0).
\]
Moreover,
\[
 \int_1^\infty\frac{H(t)}{t^{q+1}}\,dt
 =\int_1^\infty\frac{dt}{t[\log(e+t)]^2}<\infty,
\]
because the integrand is bounded on $[1,e]$ and the tail
is bounded by the integral of $1/[t(\log t)^2]$.
For every $1\le p<q$,
\[
 \frac{t^p}{H(t)}
 =\frac{[\log(e+t)]^2}{t^{q-p}}
 \longrightarrow0
 \qquad(t\to\infty).
\]
After also accounting for a bounded interval, we obtain
a constant $C_p<\infty$ such that
\[
 t^p\le C_p(1+H(t))
 \qquad(t\ge0).
\]
Thus $\widehat\Psi$ is finite, nonnegative, nondecreasing,
and satisfies the same tail-integrability condition as $\Psi$.
It is therefore enough to construct $u=g\circ\Phi$ with
finite $\widehat\Psi$-energy, since this controls both the
prescribed energy and all subcritical power energies.

We first fix the image radii and annuli:
\[
 t_k=r_0 2^{-k},
 \qquad
 A_k=\{t_{k+1}\le r\le t_k\},
 \qquad k\ge0.
\]
Each $A_k$ is compact and disjoint from $J$. The local
Lipschitz neighborhoods of $g$ therefore admit a finite
subcover of $A_k$. Choose $L_k\ge1$ to bound the Lipschitz
constants on these neighborhoods. This gives a common local
bound near every point of $A_k$; no estimate for arbitrary
pairs of points in the whole annulus is needed.
The quantities $t_k$ and $L_k$ are now fixed, independently
of the source radii to be chosen below.

Let $(s_k)$ be any sequence satisfying
\[
 s_0=r_0,
 \qquad
 0<s_{k+1}\le s_k/2
 \qquad(k\ge0).
\]
Then $s_k\le r_0 2^{-k}=t_k$ and $s_k\to0$.
Define $\varphi(0)=0$, let $\varphi(r)=r$ for $r\ge r_0$,
and interpolate affinely between consecutive pairs
$(s_k,t_k)$:
\[
 \varphi(r)=t_{k+1}
 +\frac{t_k-t_{k+1}}{s_k-s_{k+1}}(r-s_{k+1}),
 \qquad s_{k+1}\le r\le s_k.
\]
The affine pieces have positive slopes and agree at their
common endpoints. Continuity at zero follows from
\[
 0\le\varphi(r)\le t_k
 \qquad(0\le r\le s_k),
\]
since $t_k\to0$. Hence $\varphi$ is an increasing
homeomorphism of $[0,1]$. Moreover, every compact subinterval
of $(0,1]$ meets only finitely many interpolation pieces.
Lemma~\ref{lem:radial-map} therefore gives a radial
self-homeomorphism
\[
 \Phi([y,z,r])=[y,z,\varphi(r)]
\]
that preserves each simplex and is locally bi-Lipschitz
on $Z\setminus J$. Consequently, $u=g\circ\Phi$ is locally
Lipschitz there. Figure~\ref{fig:radial-interpolation}
illustrates the interpolation.

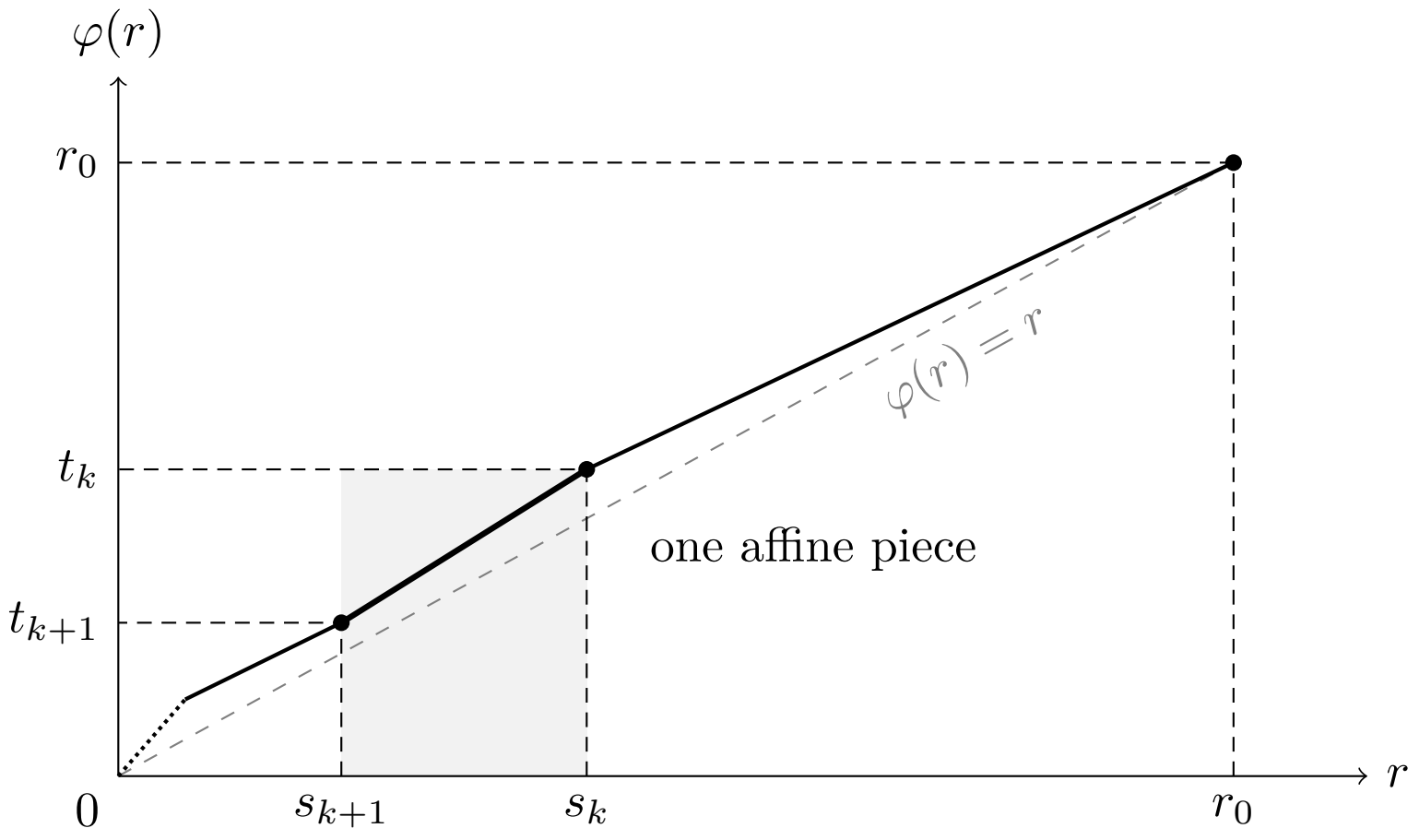
\begin{figure}[H]
\centering
\begin{tikzpicture}[x=8cm,y=4.4cm,font=\small]
 \fill[black!5] (.20,0) rectangle (.42,.5);
 \draw[->] (0,0)--(1.12,0) node[right] {$r$};
 \draw[->] (0,0)--(0,1.14) node[above] {$\varphi(r)$};
 \draw[gray,dashed] (0,0)--(1,1);
 \node[gray,rotate=29] at (.76,.68) {$\varphi(r)=r$};
 \draw[thin,densely dashed] (.20,0)--(.20,.25)--(0,.25);
 \draw[thin,densely dashed] (.42,0)--(.42,.5)--(0,.5);
 \draw[thin,densely dashed] (1,0)--(1,1)--(0,1);
 \draw[thick,densely dotted] (0,0)--(.06,.125);
 \draw[thick] (.06,.125)--(.20,.25)--(.42,.5)--(1,1);
 \draw[very thick] (.20,.25)--(.42,.5);
 \fill (.20,.25) circle[radius=1.7pt];
 \fill (.42,.5) circle[radius=1.7pt];
 \fill (1,1) circle[radius=1.7pt];
 \node[below left] at (0,0) {$0$};
 \node[below] at (.20,0) {$s_{k+1}$};
 \node[below] at (.42,0) {$s_k$};
 \node[below] at (1,0) {$r_0$};
 \node[left] at (0,.25) {$t_{k+1}$};
 \node[left] at (0,.5) {$t_k$};
 \node[left] at (0,1) {$r_0$};
 \node[anchor=west] at (.46,.37) {one affine piece};
\end{tikzpicture}
\caption{Radial interpolation. The image levels are fixed
first, and the source radii are then chosen to control the
energy. The highlighted piece maps $[s_{k+1},s_k]$ onto
$[t_{k+1},t_k]$; the dotted part continues the construction
towards zero. The diagram is schematic and not drawn to scale.}
\label{fig:radial-interpolation}
\end{figure}
Write
$
 B_k=\{s_{k+1}<r<s_k\},
$
so that $\Phi(B_k)\subset A_k$.
On this source annulus, the interpolation formula gives
\[
 \varphi(r)\le t_k,
 \qquad
 \varphi'(r)
 =\frac{t_k/2}{s_k-s_{k+1}}
 \le\frac{t_k}{s_k},
\]
where the last inequality uses
$s_k-s_{k+1}\ge s_k/2$.
Also,
\[
 \frac{1-\varphi(r)}{1-r}
 \le\frac1{1-r_0}<2.
\]
Lemma~\ref{lem:radial-map} therefore yields
\[
 |D_\Delta\Phi|
 \le C\left(1+\frac{t_k}{s_k}+\frac{t_k}{r}\right)
 \quad\text{a.e. on }\Delta^\circ\cap B_k
\]
for every maximal simplex $\Delta$, with $C$ depending only
on the fixed geometry.

To estimate the composition, take
$x\in\Delta^\circ\cap B_k$ at which both $u$ and $\Phi$
are differentiable. Since $\Phi(x)\in A_k$, it belongs
to one of the chosen neighborhoods on which $g$ is
$L_k$-Lipschitz. By continuity of $\Phi$, for all sufficiently
small increments $h$ within $\Delta^\circ$,
\[
 |u(x+h)-u(x)|
 \le L_k|\Phi(x+h)-\Phi(x)|.
\]
Taking directional difference quotients and then the
supremum over unit tangent vectors gives
\[
 |D_\Delta u(x)|\le L_k|D_\Delta\Phi(x)|.
\]
Both derivatives exist almost everywhere by local Lipschitz
regularity; differentiability of $g$ at $\Phi(x)$ is not
needed for this argument. Thus
\[
 |D_\Delta u|
 \le CL_k\left(1+\frac{t_k}{s_k}+\frac{t_k}{r}\right)
 \quad\text{a.e. on }\Delta^\circ\cap B_k.
\]
Since $r\le s_k\le t_k$,
\[
 1+\frac{t_k}{s_k}+\frac{t_k}{r}
 \le \frac{3t_k}{r}.
\]
After absorbing the fixed factor into $C_1\ge1$, we obtain
\begin{equation}\label{eq:radial-bound}
 |D_\Delta u|\le\frac{\Lambda_k}{r}
 \quad\text{a.e. on }\Delta^\circ\cap B_k,
 \qquad
 \Lambda_k=C_1L_kt_k.
\end{equation}
In particular, $\Lambda_k/s_k\ge1$.
Crucially, $\Lambda_k$ depends only on the already fixed
image annulus, its local Lipschitz bounds, and the geometry;
it does not depend on any source radius.

We next combine \eqref{eq:radial-bound} with the volume
formula \eqref{eq:join-volume}.
For $\Delta=\tau^{q-1}*\eta^d$, monotonicity of
$\widehat\Psi$ gives
\[
\begin{aligned}
 &\int_{\Delta^\circ\cap B_k}
 \widehat\Psi(|D_\Delta u|)\,d\Haus_Z^{q+d}\le
 c_\Delta
 \int_{\tau^\circ}\int_{\eta^\circ}
 \int_{s_{k+1}}^{s_k}
 \widehat\Psi(\Lambda_k/r)
 r^{q-1}(1-r)^d\,dr\,dz\,dy.
\end{aligned}
\]
The $y$- and $z$-domains have fixed finite coordinate volumes,
and $(1-r)^d\le1$. When $d=0$, the $z$-integration is omitted.
Summing over the finitely many maximal simplices, enlarging
the radial interval, and substituting $t=\Lambda_k/r$, we
therefore obtain
\begin{equation}\label{eq:growth-tail-bound}
\begin{aligned}
& \sum_{\Delta\in\Ts_{q+d}(Z)}
 \int_{\Delta^\circ\cap B_k}
 \widehat\Psi(|D_\Delta u|)\,d\Haus_Z^{q+d}\le
 C_0\int_{s_{k+1}}^{s_k}
 \widehat\Psi(\Lambda_k/r)r^{q-1}\,dr\\
 &\qquad\qquad\le
 C_0\int_0^{s_k}
 \widehat\Psi(\Lambda_k/r)r^{q-1}\,dr=
 C_0\Lambda_k^q
 \int_{\Lambda_k/s_k}^{\infty}
 \frac{\widehat\Psi(t)}{t^{q+1}}\,dt.
\end{aligned}
\end{equation}
Here $C_0>0$ depends only on the fixed complex.
The coefficients $\Lambda_k$ are fixed, and the bound holds for
every $s_{k+1}\le s_k/2$, so Lemma~\ref{lem:tail-selection} applies.
Keeping $\Lambda_k$ inside the argument until the substitution
avoids any doubling assumption on $\widehat\Psi$.

Apply Lemma~\ref{lem:tail-selection} with $a=r_0$, the coefficients
from \eqref{eq:radial-bound}, the constant in \eqref{eq:growth-tail-bound},
and $\widehat\Psi$. The resulting halving sequence makes the $k$th
bound in \eqref{eq:growth-tail-bound} at most $2^{-k}$ for $k\ge1$.
Using these radii in the interpolation proves summability of the
inner-annulus energies.

It remains to estimate the energy on $\{r\ge s_1\}$,
which includes the first annulus $B_0$ and the region
where $\Phi$ is the identity.
This set is compact and disjoint from $J$.
Since the final map $u$ is locally Lipschitz on $Z\setminus J$,
a finite cover by Lipschitz neighborhoods gives a finite
bound $M_0$ for its simplexwise derivatives there.
Hence
\[
 \sum_{\Delta\in\Ts_{q+d}(Z)}
 \int_{\Delta^\circ\cap\{r\ge s_1\}}
 \widehat\Psi(|D_\Delta u|)\,d\Haus_Z^{q+d}
 \le
 \widehat\Psi(M_0)\Haus_Z^{q+d}(Z)<\infty.
\]
The annuli with $k\ge1$ cover $\{0<r<s_1\}$ apart from
the interpolation levels. On each maximal simplex, $r$
is a nonconstant affine function, so each level $r=s_k$
has zero $(q+d)$-dimensional measure.
Their countable union and the lower-dimensional skeleton
are therefore null sets.
Combining the estimates yields
\[
 E_{\widehat\Psi}(u;Z)<\infty,
 \qquad
 E_\Psi(u;Z)\le E_{\widehat\Psi}(u;Z)<\infty.
\]
Finally, for every $1\le p<q$, the comparison with $H$
established at the beginning gives
\[
\begin{aligned}
 \sum_{\Delta\in\Ts_{q+d}(Z)}
 \int_{\Delta^\circ}|D_\Delta u|^p\,d\Haus_Z^{q+d}
 &\le
 C_p\left(
 \Haus_Z^{q+d}(Z)
 +\sum_{\Delta\in\Ts_{q+d}(Z)}
 \int_{\Delta^\circ}H(|D_\Delta u|)\,d\Haus_Z^{q+d}
 \right)\\
 &\le
 C_p\bigl(
 \Haus_Z^{q+d}(Z)+E_{\widehat\Psi}(u;Z)
 \bigr)<\infty.
\end{aligned}
\]
On every maximal simplex interior, local Lipschitz
regularity ensures that the derivative estimated above
is the weak derivative. Its global $L^p$-integrability,
together with the boundedness of $u$, gives
$
 u|_{\Delta^\circ}\in W^{1,p}(\Delta^\circ,\R^N).
$
Since $u$ is continuous on $Z$ and the complex is finite,
we conclude that $u\in W^{1,p}(Z,\R^N)$ for every
$1\le p<q$.
The homeomorphism and local bi-Lipschitz properties of
$\Phi$ follow from Lemma~\ref{lem:radial-map}.
Moreover, $\Phi$ fixes $J$ and equals the identity on
$\{r\ge r_0\}$, hence on $Z\setminus U$.
This completes the proof.
\end{proof}

\subsection{Simultaneous integrability and relative approximation}

For a countable family, we combine its members into one growth
function whose tail integral is finite and which bounds each member
up to a constant.
\begin{corollary}\label{cor:simultaneous}
Under the geometric and mapping assumptions of Theorem~\ref{thm:radial},
let $(\Psi_j)_{j\ge1}$ be a prescribed countable family of finite,
nonnegative, nondecreasing functions on $[0,\infty)$, with
\[
 I_j:=\int_1^\infty\frac{\Psi_j(t)}{t^{q+1}}\,dt<\infty\qquad(j\ge1).
\]
For every neighborhood $U$ of $J$, one radial map $\Phi$ has all the
conclusions of the theorem and satisfies
\[
 E_{\Psi_j}(g\circ\Phi;Z)<\infty\qquad(j\ge1).
\]
\end{corollary}

\begin{proof}
Define
\[
 \Psi(t)=\sum_{j=1}^{\infty}
 \frac{2^{-j}}{1+I_j}\Psi_j(t).
\]
We first verify that this series is finite at every $t\ge0$.
For $s\ge\max\{1,t\}$, monotonicity gives
$\Psi_j(s)\ge\Psi_j(t)$, and hence
\[
\begin{aligned}
 I_j
 &\ge
 \int_{\max\{1,t\}}^{\infty}
 \frac{\Psi_j(s)}{s^{q+1}}\,ds\ge
 \Psi_j(t)\int_{\max\{1,t\}}^{\infty}s^{-q-1}\,ds=\frac{\Psi_j(t)}{q\max\{1,t\}^q}.
\end{aligned}
\]
Consequently,
\[
\begin{aligned}
 \Psi(t)
 &\le q\max\{1,t\}^q
 \sum_{j=1}^{\infty}2^{-j}\frac{I_j}{1+I_j}\le q\max\{1,t\}^q<\infty.
\end{aligned}
\]
Thus the defining series converges at every finite $t$.
Since its coefficients are positive and each $\Psi_j$ is
nonnegative and nondecreasing, the same properties hold for
$\Psi$. The summands are nonnegative and measurable, so Tonelli's
theorem gives
\[
\begin{aligned}
 \int_1^{\infty}\frac{\Psi(t)}{t^{q+1}}\,dt
 &=
 \sum_{j=1}^{\infty}\frac{2^{-j}}{1+I_j}
 \int_1^{\infty}\frac{\Psi_j(t)}{t^{q+1}}\,dt=
 \sum_{j=1}^{\infty}2^{-j}\frac{I_j}{1+I_j}
 \le \sum_{j=1}^{\infty}2^{-j}=1.
\end{aligned}
\]
Therefore $\Psi$ satisfies all the growth assumptions of
Theorem~\ref{thm:radial}.

For the prescribed neighborhood $U$ of $J$, apply that theorem
to $\Psi$. It yields a radial map $\Phi$ with all the geometric
and Sobolev conclusions of the theorem and
$
 E_\Psi(g\circ\Phi;Z)<\infty.
$
For each fixed $j\ge1$, nonnegativity of the other summands
in the definition of $\Psi$ gives
\[
 \frac{2^{-j}}{1+I_j}\Psi_j(t)\le\Psi(t)
 \qquad(t\ge0).
\]
Applying this inequality to $|D_\Delta(g\circ\Phi)|$,
integrating on each maximal simplex, and summing, we obtain
\[
 E_{\Psi_j}(g\circ\Phi;Z)
 \le 2^j(1+I_j)E_\Psi(g\circ\Phi;Z)<\infty.
\]
The same map $\Phi$ therefore works for every $j\ge1$,
although the resulting energy bounds may depend on $j$.
\end{proof}

The radial map depends on the prescribed family. Each of the resulting
energies is finite, with a bound that may depend on the index.
The conclusion also holds for a nonnegative Borel function $\Psi$
whose nondecreasing envelope
$
 \Psi^\uparrow(t)=\sup_{0\le s\le t}\Psi(s)
$
satisfies $\int_1^\infty\Psi^\uparrow(t)t^{-q-1}\,dt<\infty$.
The tail condition makes this envelope finite at every finite $t$.
Applying the theorem to $\Psi^\uparrow$ and using
$\Psi\le\Psi^\uparrow$ gives the assertion.

\begin{corollary}\label{cor:uniform-join}
Under the hypotheses of Theorem~\ref{thm:radial} or Corollary~\ref{cor:simultaneous}, for every
$\eta>0$ the radial map can be chosen so that
$u=g\circ\Phi$ retains all the corresponding conclusions and
\[
 \|\Phi-\id\|_{\infty,Z}<\eta,\qquad
 \|\Phi^{-1}-\id\|_{\infty,Z}<\eta,\qquad
 \|u-g\|_{\infty,Z}<\eta.
\]
Moreover, $u|_J=g|_J$ and $u(Z)=g(Z)$.
If $g$ is a homeomorphism onto its image, then one can also
require
\[
 \|u-g\|_{\infty,Z}
 +\|u^{-1}-g^{-1}\|_{\infty,g(Z)}<\eta.
\]
The local bi-Lipschitz property off $J$ is retained when
$g$ has it.
\end{corollary}

\begin{proof}
Put $D=\max_{y\in K,\,z\in J}|y-z|$ and define
\[
 \omega_g(t)=
 \sup\{|g(x)-g(x')|:x,x'\in Z,\ |x-x'|\le t\}.
\]
Since $g$ is continuous on the compact space $Z$, it is
uniformly continuous, and hence $\omega_g(t)\to0$ as
$t\downarrow0$. Choose $0<r_0<1/2$ so small that
$
 Dr_0+\omega_g(Dr_0)<\eta.$
Apply Theorem~\ref{thm:radial}, or
Corollary~\ref{cor:simultaneous}, with $U=\{r<r_0\}$.
The resulting radial map $\Phi$ has all the corresponding
energy and Sobolev properties, and its radial function
$\varphi$ equals the identity on $[r_0,1]$.
Since $\varphi$ is increasing and fixes both $0$ and $r_0$,
\[
 \varphi([0,r_0])=[0,r_0],\qquad
 \varphi^{-1}([0,r_0])=[0,r_0].
\]
The displacement identity $\Phi(x)-x=(\varphi(r)-r)(y-z)$,
and its inverse version, therefore give
\[
 \|\Phi-\id\|_{\infty,Z}\le Dr_0,
 \qquad
 \|\Phi^{-1}-\id\|_{\infty,Z}\le Dr_0.
\]
These bounds depend only on the cutoff radius.

Set $u=g\circ\Phi$. By the definition and monotonicity of
$\omega_g$,
\[
 |u(x)-g(x)|
 =|g(\Phi(x))-g(x)|
 \le\omega_g(|\Phi(x)-x|)
 \le\omega_g(Dr_0)
 \qquad(x\in Z).
\]
Hence
\[
 \|u-g\|_{\infty,Z}\le\omega_g(Dr_0)<\eta,
\]
and the two displacement bounds are also strictly less
than $\eta$ by the choice of $r_0$.
Since $\Phi$ is a self-homeomorphism of $Z$ fixing $J$,
\[
 u|_J=g|_J,
 \qquad
 u(Z)=g(\Phi(Z))=g(Z).
\]
If $g$ is a homeomorphism onto its image, then so is $u$,
and their inverses are defined on the same set $g(Z)$.
Using $u^{-1}=\Phi^{-1}\circ g^{-1}$ and the surjectivity
of $g^{-1}:g(Z)\to Z$, we obtain
\[
\begin{aligned}
 \|u^{-1}-g^{-1}\|_{\infty,g(Z)}
 &=
 \|\Phi^{-1}\circ g^{-1}-g^{-1}\|_{\infty,g(Z)}=
 \|\Phi^{-1}-\id\|_{\infty,Z}\le Dr_0.
\end{aligned}
\]
Combining the forward and inverse estimates yields
\[
 \|u-g\|_{\infty,Z}
 +\|u^{-1}-g^{-1}\|_{\infty,g(Z)}
 \le\omega_g(Dr_0)+Dr_0<\eta.
\]

Finally, $\Phi$ maps $Z\setminus J$ onto itself and is
locally bi-Lipschitz there. If $g$ has this property,
then $u=g\circ\Phi$ retains it by composition.
All the prescribed energy and Sobolev conclusions hold
for this same map, since the theorem or corollary was
applied after fixing the required cutoff radius $r_0$.
\end{proof}

\subsection{Logarithmic energy estimates}

For powers, the tail condition reads
\[
 \int_1^\infty t^{p-q-1}\,dt<\infty\quad\Longleftrightarrow\quad p<q.
\]
Dividing the critical power $t^q$ by suitable logarithmic factors
makes the tail integral converge. The iterated-logarithmic scale below
gives both families of estimates for a single map.
Logarithmic derivative energies also arise in the planar theory of
finite distortion. Under exponential integrability of the distortion,
Astala, Gill, Rohde, and Saksman~\cite[Theorem 1.1]{AGRS} obtain
sharp logarithmic integrability estimates for the derivative.
\begin{corollary}\label{cor:iterated-log-join}
Under the geometric and mapping hypotheses of
Theorem~\ref{thm:radial}, $\Phi$ can be chosen so that
$u=g\circ\Phi$ satisfies
\[
 \sum_{\Delta\in\Ts_{q+d}(Z)}\int_{\Delta^\circ}
 \frac{|D_\Delta u|^q}
 {\log(e+|D_\Delta u|)
 [\log\log(e^e+|D_\Delta u|)]^{1+\varepsilon}}
 \,d\Haus_Z^{q+d}<\infty
 \qquad(\varepsilon>0).
\]
The same map also satisfies
\[
 \sum_{\Delta\in\Ts_{q+d}(Z)}\int_{\Delta^\circ}
 \frac{|D_\Delta u|^q}{[\log(e+|D_\Delta u|)]^{1+\varepsilon}}
 \,d\Haus_Z^{q+d}<\infty
 \qquad(\varepsilon>0),
\]
and belongs to $W^{1,p}(Z,\R^N)$ for every $1\le p<q$.
The radial map may be chosen to satisfy all the relative approximation
properties in Corollary~\ref{cor:uniform-join} and to equal the identity
outside any prescribed neighborhood of $J$.
\end{corollary}

\begin{proof}
Write
\[
 L(t)=\log(e+t),\qquad
 M(t)=\log\log(e^e+t),\qquad
 a_j=1+\frac1j.
\]
For $j\ge1$, set
\[
 \Theta_j(t)=\frac{t^q}{L(t)M(t)^{a_j}},
 \qquad t\ge0.
\]

Since $L(t),M(t)\ge1$, each $\Theta_j$ is finite,
nonnegative, and continuous on $[0,\infty)$, with
$\Theta_j(0)=0$. For $t>0$, logarithmic differentiation gives
\[
\begin{aligned}
 \frac{t\Theta_j'(t)}{\Theta_j(t)}
 &=q-\frac{tL'(t)}{L(t)}
     -\frac{a_jtM'(t)}{M(t)}=q-\frac{t}{(e+t)L(t)}
     -\frac{a_jt}
     {(e^e+t)\log(e^e+t)M(t)}.
\end{aligned}
\]
The two subtracted terms are bounded above by $1$ and
$a_j/e$, respectively, because
$L(t),M(t)\ge1$ and $\log(e^e+t)\ge e$.
Using $a_j\le2$ and $q\ge2$, we obtain
\[
 \frac{t\Theta_j'(t)}{\Theta_j(t)}
 \ge q-1-\frac{a_j}{e}
 \ge 1-\frac2e>0.
\]
Thus $\Theta_j$ is nondecreasing on $[0,\infty)$.
To verify the tail condition, observe that
\[
 \int_1^\infty\frac{\Theta_j(t)}{t^{q+1}}\,dt
 =\int_1^\infty\frac{dt}{tL(t)M(t)^{a_j}}.
\]
The integral over $[1,e^e]$ is finite, since its integrand
is bounded above by $1/t$. For $t\ge e^e$,
\[
 L(t)\ge\log t,\qquad
 M(t)\ge\log\log t\ge1.
\]
Consequently,
\[
\begin{aligned}
 \int_{e^e}^\infty\frac{dt}{tL(t)M(t)^{a_j}}
 &\le
 \int_{e^e}^\infty
 \frac{dt}{t\log t\,(\log\log t)^{1+1/j}}=\int_1^\infty v^{-1-1/j}\,dv
 =j<\infty,
\end{aligned}
\]
where $v=\log\log t$ and $dv=dt/(t\log t)$.
Hence every $\Theta_j$ satisfies the growth assumptions
of Corollary~\ref{cor:simultaneous}.

For a prescribed neighborhood $U$ of $J$, apply that
corollary to the entire family $(\Theta_j)_{j\ge1}$.
It gives a single radial map $\Phi$, equal to the identity
on $Z\setminus U$, such that $u=g\circ\Phi$ satisfies
\[
 E_{\Theta_j}(u;Z)<\infty
 \qquad(j\ge1).
\]
The relative approximation bounds in
Corollary~\ref{cor:uniform-join} may be imposed in the same
construction by choosing the cutoff neighborhood sufficiently
small and contained in $U$.

Now fix $\varepsilon>0$ and choose $j\ge1$ such that
$1/j\le\varepsilon$. Since $M(t)\ge1$,
\[
 \frac{t^q}{L(t)M(t)^{1+\varepsilon}}
 \le
 \frac{t^q}{L(t)M(t)^{1+1/j}}
 =\Theta_j(t)
 \qquad(t\ge0).
\]
Applying the comparison to the derivative and integrating bounds
the required energy by $E_{\Theta_j}(u;Z)<\infty$.
Only the comparison index $j$ depends on $\varepsilon$;
the map $u$ has already been fixed. Thus the
iterated-logarithmic estimate holds for every
$\varepsilon>0$ for this same map.

Fix $\delta>0$.
Since $a_1=2$, for $t>0$ we have
\[
 \frac{t^q/L(t)^{1+\delta}}{\Theta_1(t)}
 =\frac{M(t)^2}{L(t)^\delta}
 \longrightarrow0
 \qquad(t\to\infty).
\]
Together with boundedness on compact intervals, this yields
$t^q/L(t)^{1+\delta}\le C_\delta(1+\Theta_1(t))$.
Integration over the finite-volume complex gives every
single-logarithmic estimate without changing the map.

Finally, Corollary~\ref{cor:simultaneous} retains the
Sobolev conclusions of Theorem~\ref{thm:radial}, so
$u\in W^{1,p}(Z,\R^N)$ for every $1\le p<q$.
Together with the relative choice of $\Phi$ above,
this proves all the assertions.
\end{proof}

The subcritical implication also follows directly from
$t^p=o\bigl(t^q/[\log(e+t)]^{1+\varepsilon}\bigr)$ as $t\to\infty$.

\section{Sobolev parametrizations of the Edwards sphere}\label{sec:application}
The general theorem requires an initial map that is locally
Lipschitz off the suspension circle. We first obtain this regularity
while preserving the prescribed values on the circle, and then
apply the radial construction to control the derivative energy.

We now apply the general construction to the polyhedral Edwards sphere
\[
 X=H^3*J,\qquad J=S^0*S^0,\qquad \Gamma=J\subset X.
\]
Both $X$ and $S^5\subset\R^6$ carry their fixed induced Euclidean metrics.
\subsection{Lipschitz regularization off the suspension circle}\label{sec:approximation-input}

A Lipschitz manifold here means a second-countable topological
manifold equipped with a metric and coordinate charts that are
locally bi-Lipschitz with respect to that metric and the Euclidean
metric. Thus both a chart and its inverse are locally Lipschitz;
no common Lipschitz constant for all charts is required.
Unless stated otherwise, the manifolds are without boundary.

For the Edwards sphere, we verify that $X\setminus\Gamma$ is a
Lipschitz $5$-manifold without boundary. Let
$x\in X\setminus\Gamma$ lie in the relative interior of
$\sigma=\alpha*\beta$, where $\alpha$ is a simplex of $H^3$
and $\beta$ is a simplex of $J$, possibly empty. Since
$\Gamma=J$, the condition $x\notin\Gamma$ ensures that
$\alpha$ is nonempty.

Recall that a simplex belongs to the link of $\sigma$ if it
has no vertex in common with $\sigma$ and its join with
$\sigma$ is a simplex of the ambient complex. In $X=H^3*J$,
these two conditions can be checked separately in the two
factors. Consequently,
\[
 \Lk_X(\alpha*\beta)
 =\Lk_{H^3}(\alpha)*\Lk_J(\beta).
\]
We assign dimension $-1$ to the empty simplex and use
$S^{-1}$ for the complex consisting only of the empty simplex.
It is the identity for simplicial joins and represents the
link of a maximal simplex.

All sphere identifications below are in the piecewise linear
category. Since $H^3$ has a piecewise linear manifold
triangulation and $\alpha$ is nonempty,
$
 \Lk_{H^3}(\alpha)\cong S^{2-\dim\alpha}.
$
Likewise, since $J$ is a triangulated circle,
$
 \Lk_J(\beta)\cong S^{-\dim\beta}.
$
For nonempty $\beta$, this is the usual sphere-link property
of a manifold triangulation. If $\beta$ is empty, its link
is the whole complex $J\cong S^1$, consistent with
$\dim\beta=-1$.
Using the fact that the join of piecewise linear spheres
of dimensions $a$ and $b$ is a piecewise linear sphere of
dimension $a+b+1$, with the same convention for $S^{-1}$,
we obtain
\[
\begin{aligned}
 \Lk_X(\sigma)
 &\cong S^{2-\dim\alpha}*S^{-\dim\beta}\cong S^{3-\dim\alpha-\dim\beta}=S^{4-\dim\sigma}.
\end{aligned}
\]
The last equality uses
$\dim\sigma=\dim\alpha+\dim\beta+1$.
At a point in the relative interior of $\sigma$, the standard
piecewise linear neighborhood description has local model
$
 \R^{\dim\sigma}\times c\Lk_X(\sigma),
$
where the first factor corresponds to directions along
$\sigma$ and the cone factor to directions transverse to it.
Substituting the link computation gives
\[
 \R^{\dim\sigma}\times cS^{4-\dim\sigma}
 \cong
 \R^{\dim\sigma}\times\R^{5-\dim\sigma}
 \cong\R^5.
\]
Here $cL$ denotes the open cone on $L$. When
$\dim\sigma=5$, the link is $S^{-1}$ and the cone factor
is interpreted as a point. Because the link is a sphere
in the piecewise linear category, these local coordinates
can be chosen piecewise linear, rather than merely
topological.

To check compatibility with the fixed metric, restrict such
a chart to a sufficiently small compact polyhedral
neighborhood of $x$ contained in $X\setminus\Gamma$.
After finite subdivisions, both the chart and its inverse
are affine on each simplex of their respective domains.
The finite piecewise affine argument from the preliminaries
therefore makes both maps Lipschitz for the induced
Euclidean metrics. Restricting to the interior of this
neighborhood gives a bi-Lipschitz coordinate chart at $x$,
including across the faces of the triangulation.
The chart constants may depend on the neighborhood; no
uniform control as $x$ approaches $\Gamma$ is asserted.

Second countability is inherited from the finite Euclidean
realization of $X$. The local models are Euclidean spaces,
rather than half-spaces, so the resulting Lipschitz
$5$-manifold has no boundary. The exclusion of $\Gamma$
is essential to this argument: if $\sigma\subset\Gamma$,
then $\alpha$ is empty and
$
 \Lk_{H^3}(\alpha)=H^3,
$
rather than a sphere supplied by the link of a nonempty
simplex. Thus the preceding sphere-link argument establishes
the required structure only on $X\setminus\Gamma$.

For the underlying theory of Lipschitz structures, see
Sullivan~\cite{Sullivan}. We use the Lipschitz case of
the approximation theorem of Tukia and
V\"ais\"al\"a~\cite[Corollary~4.5, p.~321]{TV}.
If $M$ and $N$ are $n$-dimensional Lipschitz manifolds
without boundary, with $n\ge2$ and $n\ne4$, then for every
homeomorphism $h:M\to N$ and every continuous function
$\varepsilon:M\to(0,\infty)$, there is a locally
bi-Lipschitz homeomorphism $g:M\to N$ such that
\[
 d_N(g(x),h(x))<\varepsilon(x)
 \qquad(x\in M).
\]
The manifolds need not be compact, and the positive function
$\varepsilon$ need not have a positive lower bound on $M$.
This pointwise form of approximation allows the error to
tend to zero as points approach the omitted suspension circle,
as required in the relative construction below.
The dimension used in this approximation step is the
manifold dimension $n=5$; the transverse dimension $q=4$
enters only in the subsequent energy estimates.
The term LIP homeomorphism in the source means a
homeomorphism that is locally bi-Lipschitz, not necessarily
globally bi-Lipschitz; see~\cite[Section~2.1]{TV}.

\begin{lemma}\label{lem:regularization}
For every homeomorphism $h_0:X\to S^5$ and every $\epsilon>0$,
there is a homeomorphism $g:X\to S^5$, locally bi-Lipschitz on
$X\setminus\Gamma$, such that $g|_\Gamma=h_0|_\Gamma$ and
$d_{\mathrm{hom}}(g,h_0)<\epsilon$.
\end{lemma}

\begin{proof}
Since $h_0^{-1}$ is continuous on the compact sphere $S^5$,
it admits a nondecreasing modulus of continuity $\omega$
with $\omega(t)\to0$ as $t\downarrow0$, such that
\[
 d_X(h_0^{-1}(y),h_0^{-1}(y'))
 \le\omega(d_{S^5}(y,y'))
 \qquad(y,y'\in S^5).
\]
Choose $\delta>0$ so small that
$
 \delta+\omega(\delta)<\epsilon.
$
This choice depends only on the given homeomorphism $h_0$
and the prescribed approximation error.

Set
\[
 M=X\setminus\Gamma,
 \qquad
 N=S^5\setminus h_0(\Gamma).
\]
The preceding discussion shows that $M$ is a Lipschitz
$5$-manifold without boundary. Since $\Gamma$ is compact,
$h_0(\Gamma)$ is closed, so $N$ is an open smooth
$5$-manifold and hence also a Lipschitz manifold without
boundary. Moreover, $h_0|_M:M\to N$ is a homeomorphism.
The function
\[
 x\longmapsto\min\{\delta,d_X(x,\Gamma)\}
\]
is continuous and strictly positive on $M$, because
$\Gamma$ is closed and $x\notin\Gamma$.
The approximation theorem therefore applies in dimension
$n=5$ and gives a locally bi-Lipschitz homeomorphism
$\widetilde g:M\to N$ satisfying
\[
 d_{S^5}(\widetilde g(x),h_0(x))
 <\min\{\delta,d_X(x,\Gamma)\}
 \qquad(x\in M).
\]
The bound by $\delta$ controls the uniform error, while
the distance term forces this error to vanish as $x$
approaches $\Gamma$.

Define
\[
 g(x)=
 \begin{cases}
 \widetilde g(x),&x\in M,\\
 h_0(x),&x\in\Gamma.
 \end{cases}
\]
Continuity on the open set $M$ follows from that of
$\widetilde g$. To check continuity at $a\in\Gamma$,
take $x\in M$ approaching $a$. Since
$d_X(x,\Gamma)\le d_X(x,a)$, we have
\[
\begin{aligned}
 d_{S^5}(g(x),g(a))
 &\le
 d_{S^5}(\widetilde g(x),h_0(x))
 +d_{S^5}(h_0(x),h_0(a))\\
 &\le
 d_X(x,\Gamma)+d_{S^5}(h_0(x),h_0(a))\le
 d_X(x,a)+d_{S^5}(h_0(x),h_0(a))
 \longrightarrow0.
\end{aligned}
\]
For points $x\in\Gamma$ approaching $a$, the same
convergence follows from $g=h_0$ on $\Gamma$.
Thus $g$ is continuous on all of $X$.

The restrictions $g|_M=\widetilde g$ and $g|_\Gamma=h_0|_\Gamma$
are bijections onto $N$ and $h_0(\Gamma)$, respectively.
These image sets are disjoint and cover $S^5$, so $g$
is bijective. Since $X$ is compact and $S^5$ is Hausdorff,
$g$ is a homeomorphism. It agrees with $h_0$ on $\Gamma$
and is locally bi-Lipschitz on $X\setminus\Gamma$, where
it coincides with $\widetilde g$.

It remains to control the two terms in
$d_{\mathrm{hom}}(g,h_0)$. The approximation bound on $M$
and equality on $\Gamma$ give
\[
 \sup_{x\in X}d_{S^5}(g(x),h_0(x))\le\delta.
\]
For the inverse estimate, fix any $y\in S^5$ and put
$x=g^{-1}(y)$. Then $y=g(x)$, and the modulus of
continuity of the fixed map $h_0^{-1}$ gives
\[
\begin{aligned}
 d_X(g^{-1}(y),h_0^{-1}(y))
 =d_X(x,h_0^{-1}(g(x)))&=d_X\bigl(h_0^{-1}(h_0(x)),h_0^{-1}(g(x))\bigr)\\
 &\le\omega\bigl(d_{S^5}(h_0(x),g(x))\bigr)\le\omega(\delta).
\end{aligned}
\]
Since $y$ was arbitrary, this is a uniform bound on
$S^5$. Combining the forward and inverse estimates,
we conclude that
\[
\begin{aligned}
 d_{\mathrm{hom}}(g,h_0)
 &=
 \sup_{x\in X}d_{S^5}(g(x),h_0(x))
 +\sup_{y\in S^5}d_X(g^{-1}(y),h_0^{-1}(y))\le\delta+\omega(\delta)<\epsilon.
\end{aligned}
\]
\end{proof}

\subsection{Proof of the Edwards-sphere theorem}

\begin{proof}[Proof of Theorem~\ref{thm:edwards}]
Apply Lemma~\ref{lem:regularization} with $\epsilon=\eta/2$ to obtain
$g:X\to S^5$, locally bi-Lipschitz off $\Gamma$, with
$g|_\Gamma=h_0|_\Gamma$ and $d_{\mathrm{hom}}(g,h_0)<\eta/2$.
Regard $g$ as $\R^6$-valued through the isometric inclusion
$S^5\subset\R^6$. In the general join theorem the parameters are
\[
 K=H^3,\qquad J=\Gamma=S^0*S^0,\qquad
 q=4,\qquad d=1,\qquad N=6.
\]
Both factors are finite and pure, and $\dim X=q+d=5$.
Thus the approximation theorem uses manifold dimension $5$,
whereas the energy estimates use transverse exponent $4$.

Corollary~\ref{cor:iterated-log-join}, with relative tolerance
$\eta/2$, gives a radial self-homeomorphism $\Phi$ fixing $\Gamma$
such that $f=g\circ\Phi$ satisfies~\eqref{eq:main-iterated-energy},
all the single-logarithmic estimates, and every subcritical
simplexwise Sobolev estimate in the statement. The same choice
of $\Phi$ works for all $\varepsilon>0$ and $1\le p<4$.
Since $\Phi$ preserves $X\setminus\Gamma$ and both factors are
locally bi-Lipschitz there, $f$ has the same local regularity.
The relative approximation gives $d_{\mathrm{hom}}(f,g)<\eta/2$, and the restrictions satisfy
\[
 g|_\Gamma=h_0|_\Gamma,\qquad \Phi|_\Gamma=\id,\qquad
 f|_\Gamma=h_0|_\Gamma,
\]
and
\[
\begin{aligned}
 d_{\mathrm{hom}}(f,h_0)
 &\le d_{\mathrm{hom}}(f,g)
      +d_{\mathrm{hom}}(g,h_0)<\frac{\eta}{2}+\frac{\eta}{2}
 =\eta.
\end{aligned}
\]
This proves all the assertions.
\end{proof}

Taking $\eta=1/m$ yields a sequence converging to $h_0$ in the
uniform topology for both maps and inverses. Every map in this
sequence has all the stated finite energies, with bounds that
may depend on the map and the growth function.

\subsection{Preservation of null sets}
Local bi-Lipschitz regularity gives preservation of null sets in
both directions away from $\Gamma$. The question therefore reduces
to the measure of the suspension circle's image.
\begin{lemma}\label{lem:null-criterion}
Suppose $F:X\to S^5$ is a homeomorphism that is locally bi-Lipschitz
off $\Gamma$. Then $F$ preserves Hausdorff $5$-measure zero sets in
both directions if and only if $\Haus_{S^5}^5(F(\Gamma))=0$.
\end{lemma}

\begin{proof}
Since $\Gamma$ is a finite union of edges,
$\Haus_X^5(\Gamma)=0$. If $F$ preserves null sets in both
directions, applying the forward implication to $\Gamma$
gives $\Haus_{S^5}^5(F(\Gamma))=0$, proving necessity.

Conversely, assume that $\Haus_{S^5}^5(F(\Gamma))=0$.
By local bi-Lipschitz regularity, every point of
$X\setminus\Gamma$ has an open neighborhood on which
$F$ is bi-Lipschitz. Second countability provides a
countable subcover $(U_j)_{j\ge1}$, with
$
 X\setminus\Gamma=\bigcup_{j=1}^{\infty}U_j.
$
For each $j$, choose $L_j\ge1$ bounding the Lipschitz
constants of both $F|_{U_j}$ and its inverse on $F(U_j)$.
No uniform bound on $L_j$ is needed.

Recall that an $L$-Lipschitz map multiplies the diameter
of each covering set by at most $L$. Taking infima over
covers and then letting the diameter bound tend to zero
gives the corresponding Hausdorff outer-measure inequality.
Applying this to $F|_{U_j}$ and its inverse yields
\[
\begin{aligned}
 \Haus_{S^5}^5(F(A))
 \le L_j^5\Haus_X^5(A), \qquad
 \Haus_X^5(A)
 \le L_j^5\Haus_{S^5}^5(F(A))
 \qquad(A\subset U_j).
\end{aligned}
\]
These inequalities hold for arbitrary subsets $A$,
without a measurability assumption.

For arbitrary $E\subset X$, apply these inequalities to
$E\cap U_j$ and use the countable cover. This proves equivalence
of the nullity of $E\setminus\Gamma$ and $F(E\setminus\Gamma)$.
Since both $\Gamma$ and $F(\Gamma)$ are null, it follows that
\[
 \Haus_X^5(E)=0\quad\Longleftrightarrow\quad
 \Haus_{S^5}^5(F(E))=0\qquad(E\subset X).
\]
Monotonicity, countable subadditivity and the Lipschitz inequalities
hold for Hausdorff outer measures, so no measurability assumption
on $E$ is needed.
\end{proof}

For a prescribed $h_0$, the map in Theorem~\ref{thm:edwards}
satisfies $f(\Gamma)=h_0(\Gamma)$. The lemma therefore gives
two-way null-set preservation exactly when
$\Haus_{S^5}^5(h_0(\Gamma))=0$.

Sobolev integrability alone does not ensure preservation of
null sets. Hencl~\cite[Theorem 1.1]{Hencl} constructed Sobolev
homeomorphisms of cubes with Jacobian zero almost everywhere.
\v{C}ern\'y~\cite[Theorem 1.1]{Cerny} obtained a single such
map $v$ on $[0,1]^N$, $N\ge2$, satisfying
\[
 \sup_{0<\delta\le N-1}
 \delta\int_{[0,1]^N}|Dv|^{N-\delta}<\infty.
\]
Koskela, Mal\'y, and Z\"urcher~\cite[Theorem 1.1]{KMZModulus}
give sufficient conditions for Luzin's condition (N) by combining
Sobolev--Orlicz integrability with a quantitative modulus of continuity.
Since $f|_\Gamma=h_0|_\Gamma$, the image of the circle is determined
by the initial homeomorphism. To prove Corollary~\ref{cor:null-main},
we use the Oxtoby--Ulam theorem~\cite{OU} to choose $h_0$ with the
required measure property before carrying out the regularization
and radial construction. In the formulation
of~\cite[Definition 1.3, p.~48, and Theorem 3.1, p.~53]{Fathi}, this theorem
states that two good Borel probability measures on a compact
connected manifold without boundary, of dimension at least
two, are carried to one another by a homeomorphism. Here
a measure is good if it has no atoms and is positive on
every nonempty open set.

Define
\[
 \mu=\frac{\Haus_X^5}{\Haus_X^5(X)},\qquad
 \sigma=\frac{\Haus_{S^5}^5}{\Haus_{S^5}^5(S^5)}.
\]
The denominators are positive and finite, and both measures
have no atoms. To check positivity on a nonempty open set $U\subset X$, take
$x\in U$ and choose a maximal simplex $\Delta$ containing the
unique simplex whose relative interior contains $x$.
Such a $\Delta$ exists because $X$ is pure. If $b$ is
its barycenter, then $x_t=(1-t)x+tb$ lies in
$\Delta^\circ$ and tends to $x$ as $t\downarrow0$.
For small $t$, a sufficiently small ball in
$\operatorname{aff}\Delta$ centered at $x_t$ lies in
$U\cap\Delta^\circ$. Thus $\mu(U)>0$.
The corresponding property for $\sigma$ follows from
smooth coordinates on $S^5$. Both measures are therefore
good.

We use the notation
$(v_\#\lambda)(A)=\lambda(v^{-1}(A))$ for the pushforward of a measure.

\begin{corollary}\label{cor:null-main}
There is a homeomorphism $f:X\to S^5$, locally bi-Lipschitz on
$X\setminus\Gamma$, satisfying~\eqref{eq:main-iterated-energy} for every
$\varepsilon>0$ and hence belonging to every $W^{1,p}(X)$ with
$1\le p<4$, such that
\[
 \Haus_X^5(E)=0
 \quad\Longleftrightarrow\quad
 \Haus_{S^5}^5(f(E))=0
 \qquad(E\subset X).
\]
\end{corollary}

\begin{proof}
Choose a homeomorphism $h:X\to S^5$ by the double
suspension theorem and put $\nu=h_\#\mu$. Thus
\[
 \nu(A)=\mu(h^{-1}(A))
 \qquad\text{for every Borel set }A\subset S^5.
\]
Since $h$ is a homeomorphism and $\mu$ is a Borel
probability measure, so is $\nu$. Moreover, for every
$y\in S^5$,
\[
 \nu(\{y\})=\mu(\{h^{-1}(y)\})=0,
\]
while for every nonempty open set $V\subset S^5$,
\[
 \nu(V)=\mu(h^{-1}(V))>0,
\]
because $h^{-1}(V)$ is nonempty and open in $X$.
Thus $\nu$ is a good probability measure.

The measures $\nu$ and $\sigma$ are now defined on the
same compact connected manifold $S^5$, which has
dimension five and no boundary. The Oxtoby--Ulam theorem
therefore gives a homeomorphism $v:S^5\to S^5$ such that
\[
 v_\#\nu=\sigma.
\]
Set $h_0=v\circ h$. Then
$(h_0)_\#\mu=v_\#(h_\#\mu)=\sigma$.
This identity preserves null sets in both directions on Borel sets,
and on arbitrary null subsets by Borel regularity. Only its
consequence for $\Gamma$ is needed below.

In particular, $\Gamma$ is compact and has zero
$\Haus_X^5$-measure, so $h_0(\Gamma)$ is compact and
\[
 \sigma(h_0(\Gamma))
 =\mu(h_0^{-1}(h_0(\Gamma)))
 =\mu(\Gamma)=0.
\]
The normalization of $\sigma$ then gives
$\Haus_{S^5}^5(h_0(\Gamma))=0$.

Apply Theorem~\ref{thm:edwards} with this $h_0$ and any
$\eta>0$. It gives a homeomorphism $f:X\to S^5$,
locally bi-Lipschitz on $X\setminus\Gamma$, satisfying
the asserted energy estimates for every $\varepsilon>0$
and belonging to $W^{1,p}(X)$ for every $1\le p<4$.
Moreover, the theorem preserves the prescribed values
on the suspension circle:
\[
 f|_\Gamma=h_0|_\Gamma.
\]
Consequently,
\[
 \Haus_{S^5}^5(f(\Gamma))
 =\Haus_{S^5}^5(h_0(\Gamma))=0.
\]
The hypotheses of Lemma~\ref{lem:null-criterion} are
therefore satisfied, and it follows that
\[
 \Haus_X^5(E)=0
 \quad\Longleftrightarrow\quad
 \Haus_{S^5}^5(f(E))=0
 \qquad(E\subset X).
\]
This is the required two-way preservation of null sets,
with Hausdorff measures interpreted as outer measures
for arbitrary subsets.
\end{proof}

The identity $(h_0)_\#\mu=\sigma$ is used to choose the
initial homeomorphism. For the final map $f=g\circ\Phi$,
preservation of null sets in both directions follows from
Lemma~\ref{lem:null-criterion}; no exact transport identity
$f_\#\mu=\sigma$ is asserted. \section{Growth examples and the critical radial obstruction}\label{sec:growth}

\subsection{Growth functions and subcritical integrability}
The first example distinguishes scalar integrability conditions:
membership in every subcritical $L^p$ space does not imply finite
logarithmic energy, even for the logarithmic exponent $2$.
It is not an obstruction to Edwards-sphere parametrizations.
On the region $0<|x|<e^{-1}$ in $\R^q$, define
\[
 a(x)=\frac{[\log(1/|x|)]^{1/q}}{|x|}.
\]
For $1\le p<q$, polar coordinates and the substitution
$v=\log(1/r)$ give
\[
\begin{aligned}
 \int_{0<|x|<e^{-1}}a(x)^p\,dx
 &=
 \Haus^{q-1}(S^{q-1})
 \int_0^{e^{-1}}
 r^{q-1-p}[\log(1/r)]^{p/q}\,dr\\
 &=
 \Haus^{q-1}(S^{q-1})
 \int_1^\infty e^{-(q-p)v}v^{p/q}\,dv
 <\infty.
\end{aligned}
\]
Writing $r=|x|=e^{-v}$, we have $a(x)=e^v v^{1/q}$ and
\[
 v\le\log(e+a(x))\le\log2+v+\frac1q\log v\le C_qv
 \qquad(v\ge1).
\]
Thus $\log(e+a(x))\asymp\log(1/r)$.
Since $a(x)^q=r^{-q}\log(1/r)$, another application
of polar coordinates yields
\[
\begin{aligned}
 \int_{0<|x|<e^{-1}}
 \frac{a(x)^q}{[\log(e+a(x))]^2}\,dx
 &\asymp
 \int_0^{e^{-1}}
 \frac{r^{-q}\log(1/r)}
      {[\log(1/r)]^2}\,r^{q-1}\,dr=\int_0^{e^{-1}}\frac{dr}{r\log(1/r)}=\int_1^\infty\frac{dv}{v}
 =\infty.
\end{aligned}
\]
Therefore membership in all subcritical $L^p$ spaces does
not imply finite logarithmic energy even when
$\varepsilon=1$. In particular, the logarithmic estimates
above contain information that cannot be recovered from
the full range of subcritical power estimates alone.

The next example shows that the tail criterion applies to growth
functions with arbitrarily large doubling ratios.

\begin{example}\label{ex:nondoubling}
Fix $q\ge2$ and set
\[
 a_n=2^{2^n},\qquad
 \Psi(t)=\sum_{\{n\ge1:a_n\le t\}}\frac{a_n^q}{n^2}
 \qquad(t\ge0).
\]
Since $a_n\to\infty$, the sum has only finitely many terms
for each finite $t$. Thus $\Psi$ is finite, nonnegative,
and nondecreasing. It is a step function with a jump of
size $a_n^q/n^2$ at $t=a_n$.

All summands are nonnegative and measurable, so Tonelli's
theorem allows us to interchange the sum and the integral:
\[
\begin{aligned}
 \int_1^\infty\frac{\Psi(t)}{t^{q+1}}\,dt
 &=
 \sum_{n=1}^{\infty}\frac{a_n^q}{n^2}
 \int_{a_n}^{\infty}t^{-q-1}\,dt=
 \sum_{n=1}^{\infty}\frac{a_n^q}{n^2}
 \frac{a_n^{-q}}q=
 \frac1q\sum_{n=1}^{\infty}\frac1{n^2}
 <\infty.
\end{aligned}
\]
We next show that $\Psi$ fails the doubling condition
even for large $t$. For $n\ge2$,
\[
 a_n=a_{n-1}^2,\qquad a_{n-1}\ge4,
\]
and therefore $a_{n-1}<a_n/2<a_n$. In particular,
$\Psi(a_n/2)$ contains precisely the first $n-1$ terms,
whereas $\Psi(a_n)$ also contains the $n$th term.
Since $a_j\le a_{n-1}$ for $j<n$,
\[
\begin{aligned}
 0<\Psi(a_n/2)
 &=\sum_{j=1}^{n-1}\frac{a_j^q}{j^2}\le a_{n-1}^q\sum_{j=1}^{n-1}\frac1{j^2}\le2a_{n-1}^q.
\end{aligned}
\]
On the other hand,
\[
 \Psi(a_n)
 =\Psi(a_n/2)+\frac{a_n^q}{n^2}
 \ge\frac{a_n^q}{n^2}.
\]
Consequently,
\[
 \frac{\Psi(a_n)}{\Psi(a_n/2)}
 \ge
 \frac1{2n^2}
 \left(\frac{a_n}{a_{n-1}}\right)^q
 =
 \frac{2^{q2^{n-1}}}{2n^2}
 \longrightarrow\infty.
\]
Since $a_n/2\to\infty$, this proves that no fixed constant
$C$ can satisfy $\Psi(2t)\le C\Psi(t)$ for all sufficiently
large $t$.

Thus the general theorem genuinely allows growth functions
without a doubling condition.
\end{example}

\subsection{A critical obstruction to scalar radial reparameterization}

The tail condition in Theorem~\ref{thm:radial} is satisfied
by $t^p$ for $p<q$ and fails for $t^q$. For the twisting map below, the radial and tangential derivative
bounds force the critical energy to diverge after every admissible
scalar radial change.

Let $q\ge2$ be an integer, let $B^q$ be the open unit ball in
$\R^q$, and let $R_\theta$ rotate the first two coordinates
through angle $\theta$, leaving the others fixed.

\begin{proposition}\label{prop:critical}
Define on $\overline B^q$
\[
 G_q(x)=
 \begin{cases}
 R_{|x|^{-q}-1}x,&x\ne0,\\
 0,&x=0.
 \end{cases}
\]
Then $G_q$ is a self-homeomorphism fixing the boundary pointwise
and a smooth diffeomorphism off the origin. Let
$\varphi:[0,1]\to[0,1]$ be any increasing homeomorphism whose
restriction to every compact subinterval of $(0,1]$ is bi-Lipschitz,
and set $\Phi_\varphi(r\omega)=\varphi(r)\omega$ for
$\omega\in S^{q-1}$. Then
$G_q\circ\Phi_\varphi\notin W^{1,q}(B^q,\R^q)$. Consequently, there are a finite join $Z=K*\{0\}\subset\R^q$,
with $\dim K=q-1$, and a self-homeomorphism $g$ of $Z$, locally
bi-Lipschitz off the cone vertex, for which
$g\circ\Phi\notin W^{1,q}(Z,\R^q)$ for every scalar join
reparameterization $\Phi([y,0,r])=[y,0,\varphi(r)]$ with $\varphi$
as above.
\end{proposition}

\begin{proof}
Since rotations preserve Euclidean norms,
$|G_q(x)|=|x|$, which gives continuity at the origin.
The same radius-preserving property shows that
\[
 G_q^{-1}(x)=
 \begin{cases}
 R_{-(|x|^{-q}-1)}x,&x\ne0,\\
 0,&x=0.
 \end{cases}
\]
Both maps are continuous at zero and smooth elsewhere.
Moreover, the rotation angle vanishes when $|x|=1$.
Thus $G_q$ is a self-homeomorphism of $\overline{B^q}$
fixing the boundary pointwise, and its restriction away
from the origin is a smooth diffeomorphism.

Fix an admissible $\varphi$ and write $F=G_q\circ\Phi_\varphi$.
On each compact subinterval of $(0,1]$, $\varphi$ and its
inverse are Lipschitz. Together with the smoothness of
$x\mapsto |x|$ and $x\mapsto x/|x|$ away from zero, this
implies that $\Phi_\varphi$ and its inverse are locally
Lipschitz there. Hence $F$ is locally bi-Lipschitz off
the origin, and its classical derivative agrees almost
everywhere with its local weak derivative.
Also, $\varphi$ is locally absolutely continuous on
$(0,1]$, with $\varphi'\ge0$ almost everywhere.
The calculations below are made at differentiability
radii of $\varphi$; polar integration shows that the
excluded radii correspond to a set of zero
$q$-dimensional measure.

Let $A$ be the skew-symmetric linear map
\[
 A\omega=(-\omega_2,\omega_1,0,\ldots,0),
 \qquad
 \rho(\omega)=|A\omega|
 =(\omega_1^2+\omega_2^2)^{1/2}.
\]
Then
\[
 \frac{dR_\theta}{d\theta}=R_\theta A,
 \qquad
 \langle\omega,A\omega\rangle=0.
\]
Put $s=\varphi(r)$ and $\theta(s)=s^{-q}-1$, so that
$F(r\omega)=sR_{\theta(s)}\omega$.
Differentiating with $\omega$ fixed, and using
$\theta'(s)=-qs^{-q-1}$, gives
\[
\begin{aligned}
 \partial_rF
 &=
 \varphi'(r)R_{\theta(s)}\omega
 +sR_{\theta(s)}A\omega\,\theta'(s)\varphi'(r)=
 \varphi'(r)R_{\theta(s)}
 \bigl(\omega-qs^{-q}A\omega\bigr).
\end{aligned}
\]
The orthogonality of $\omega$ and $A\omega$ eliminates
the cross term in the squared norm. Consequently,
\[
 |\partial_rF|
 =
 \varphi'(r)
 \sqrt{1+q^2s^{-2q}\rho(\omega)^2}
 \ge
 \frac{q\varphi'(r)}{\varphi(r)^q}\rho(\omega).
\]
For the tangential estimate, take a Euclidean unit vector
$v\perp\omega$ at $x=r\omega$. Then
\[
 D|x|[v]=0,
 \qquad
 D\left(\frac{x}{|x|}\right)[v]=\frac vr.
\]
Thus neither $\varphi(r)$ nor $\theta(\varphi(r))$
varies to first order in this direction, and
\[
 DF(r\omega)v
 =\frac{\varphi(r)}rR_{\theta(s)}v,
 \qquad
 |DF(r\omega)v|=\frac{\varphi(r)}r.
\]
Since the operator norm dominates both the radial and
tangential directional norms, the inequality
$\max\{a,b\}^q\ge ab^{q-1}$ gives
\[
\begin{aligned}
 |DF(r\omega)|^q
 &\ge
 |\partial_rF|
 \left(\frac{\varphi(r)}r\right)^{q-1}\ge
 \frac{q\varphi'(r)\rho(\omega)}{\varphi(r)^q}
 \frac{\varphi(r)^{q-1}}{r^{q-1}}=
 \frac{q\varphi'(r)\rho(\omega)}
 {\varphi(r)r^{q-1}}.
\end{aligned}
\]
Although $\rho$ may vanish in some directions when $q>2$,
it is continuous and positive near
$e_1=(1,0,\ldots,0)$. Since also $0\le\rho\le1$, the constant
\[
 c_q=q\int_{S^{q-1}}\rho(\omega)\,d\Haus^{q-1}(\omega)
\]
is positive and finite.

For $0<\delta<a<1$, put
$A_{\delta,a}=\{x:\delta<|x|<a\}$.
Polar integration cancels the factor $r^{q-1}$ in the
denominator and yields
\begin{equation}\label{eq:critical-divergence}
\begin{aligned}
 \int_{A_{\delta,a}}|DF(x)|^q\,dx
 &\ge
 q\int_\delta^a\int_{S^{q-1}}
 \frac{\varphi'(r)\rho(\omega)}
      {\varphi(r)r^{q-1}}
 r^{q-1}\,d\Haus^{q-1}(\omega)\,dr=c_q\int_\delta^a
 \frac{\varphi'(r)}{\varphi(r)}\,dr=c_q\log\frac{\varphi(a)}{\varphi(\delta)}.
\end{aligned}
\end{equation}
The last equality is justified because $\varphi$ is
absolutely continuous on $[\delta,a]$ and
$\varphi(r)\ge\varphi(\delta)>0$ there. Hence
$\log\varphi$ is absolutely continuous on this interval,
with derivative $\varphi'/\varphi$ almost everywhere.
Keeping $a$ fixed and letting $\delta\downarrow0$,
we have $\varphi(\delta)\to0$, so the lower bound diverges.
If $F$ belonged to $W^{1,q}(B^q,\R^q)$, uniqueness of weak
derivatives would identify its global weak derivative
with the local derivative on every $A_{\delta,a}$.
The annular energies would then be bounded by one finite
global energy, a contradiction. Thus
\[
 G_q\circ\Phi_\varphi\notin W^{1,q}(B^q,\R^q).
\]

We now transfer this obstruction to a finite join.
Let $P\subset\R^q$ be a convex polytope containing zero
in its interior, and choose a finite linear triangulation
$K$ of $\partial P$. Coning the boundary simplices to
the origin realizes $Z=K*\{0\}$ as $P$, with
$\dim K=q-1$.
Write
\[
 P=\{x:\ell_j(x)\le1,\ j=1,\ldots,m\},
\]
where the $\ell_j$ are linear functions, and let
$R(\omega)\omega$ be the boundary point in direction
$\omega\in S^{q-1}$. Along this ray, the defining inequalities
give
\[
 \frac1{R(\omega)}=\max_{1\le j\le m}\ell_j(\omega)>0.
\]
Indeed, if all $\ell_j(\omega)$ were nonpositive, the
entire ray would lie in $P$, contradicting boundedness.
The finite maximum is Lipschitz on the sphere and has
a positive minimum by compactness. Taking its reciprocal
therefore shows that both $R$ and $1/R$ are bounded
Lipschitz functions.

Define
$
 T(r\omega)=rR(\omega)\omega,\   T(0)=0.
$
This map is a bijection from $\overline{B^q}$ onto $P$,
with inverse
\[
 T^{-1}(t\omega)=\frac{t}{R(\omega)}\omega.
\]
For $r\ge s>0$, the inequalities
$|r-s|\le|r\omega-s\eta|$ and
$s|\omega-\eta|\le|r\omega-s\eta|$ give
\[
 |T(r\omega)-T(s\eta)|
 \le\|R\|_\infty|r-s|
 +s(\|R\|_\infty+\operatorname{Lip}(R))|\omega-\eta|
 \le C|r\omega-s\eta|.
\]
The estimate extends to zero and applies to $1/R$ as well,
so $T$ is bi-Lipschitz.

The choice of $T$ preserves the radial parameter needed
for the join construction. For
$y=R(\omega)\omega\in\partial P$, we have $T(r\omega)=ry$,
and hence
\[
\begin{aligned}
 (T\circ\Phi_\varphi\circ T^{-1})(ry)
 &=T(\varphi(r)\omega)=\varphi(r)R(\omega)\omega
 =\varphi(r)y.
\end{aligned}
\]
Thus scalar radial changes on the ball correspond exactly
to the scalar join reparameterizations
$\Phi([y,0,r])=[y,0,\varphi(r)]$.
Set
$
 g=T\circ G_q\circ T^{-1}.
$
This is a fixed self-homeomorphism of $Z$, independent
of $\varphi$, and is locally bi-Lipschitz off the cone
vertex. For every admissible $\varphi$, the corresponding
composition is
\[
 \widetilde F:=g\circ\Phi
 =T\circ(G_q\circ\Phi_\varphi)\circ T^{-1}
 =T\circ F\circ T^{-1}.
\]
Let $L\ge1$ bound the Lipschitz constants of both $T$
and $T^{-1}$. From $F=T^{-1}\circ\widetilde F\circ T$,
the chain rule gives
\[
 DF(x)
 =
 DT^{-1}(\widetilde F(Tx))\,
 D\widetilde F(Tx)\,DT(x)
\]
almost everywhere on $A_{\delta,a}$, and therefore
$
 |DF(x)|\le L^2|D\widetilde F(Tx)|.
$
The chain rule is applicable almost everywhere because
the maps involved are locally bi-Lipschitz away from
zero; inverse images of their differentiability
exceptional sets are consequently null.
Moreover, the lower Lipschitz bound for $T$ gives
$
 |DT(x)v|\ge L^{-1}|v|
$
at every differentiability point in $B^q$. Thus every
singular value of $DT(x)$ is at least $L^{-1}$, and
$
 |\det DT(x)|\ge L^{-q}
$
almost everywhere. The change-of-variables formula now yields
\[
\begin{aligned}
 \int_{T(A_{\delta,a})}|D\widetilde F(y)|^q\,dy
 &=
 \int_{A_{\delta,a}}
 |D\widetilde F(Tx)|^q|\det DT(x)|\,dx\\
 &\ge
 L^{-3q}\int_{A_{\delta,a}}|DF(x)|^q\,dx\ge
 L^{-3q}c_q\log
 \frac{\varphi(a)}{\varphi(\delta)}.
\end{aligned}
\]
Since $L$ depends only on the fixed coordinate map $T$,
not on $\delta$, the right-hand side tends to infinity
as $\delta\downarrow0$. Hence the critical energy of
$\widetilde F=g\circ\Phi$ on $P$ is infinite.

The triangulation of $Z=P$ has finitely many maximal
simplices, and its lower-dimensional skeleton has zero
$q$-dimensional measure. Therefore at least one maximal
simplex $\Delta$ satisfies
\[
 \int_{\Delta^\circ}
 |D_\Delta(g\circ\Phi)|^q\,d\Haus_Z^q=\infty.
\]
The cone vertex lies on the boundary of every maximal
simplex, so $g\circ\Phi$ is locally Lipschitz on
$\Delta^\circ$. Its classical derivative there is
therefore its local weak derivative, and the divergent
integral rules out membership in
$W^{1,q}(\Delta^\circ,\R^q)$.
It follows that
$
 g\circ\Phi\notin W^{1,q}(Z,\R^q)
$
in the simplexwise sense. Since $\varphi$ was arbitrary
and $g$ was fixed independently of it, this proves the
assertion for every admissible scalar radial
reparameterization.
\end{proof}

The obstruction in Proposition~\ref{prop:critical} concerns
scalar radial precomposition of a fixed map; it does not
rule out a $W^{1,4}$ parametrization of the Edwards sphere.

The tail condition is a sufficient criterion for the general theorem.
The critical-power obstruction does not establish a necessary and
sufficient condition for arbitrary growth functions, nor does it
prove optimality of the logarithmic scales attained here.

\vspace {1cm}

\textbf{Funding}
This work was supported by Zhejiang Provincial Natural Science Foundation of China under Grant
No. LY24A010011

\vspace {0.5cm}

\textbf{Competing interests} 
The author has no relevant financial or non-financial interests to disclose.

\vspace {0.5cm}

\textbf{Data Availability}
 No data are attached to this paper.

\end{document}